\documentclass[11pt]{article}

\usepackage[T1]{fontenc}
\usepackage{lmodern}
\usepackage{microtype}
\usepackage{amsmath,amssymb,amsthm}
\usepackage{mathtools}
\usepackage{graphicx}
\usepackage{tikz}
\usepackage{booktabs}
\usepackage{array}
\usepackage[hidelinks,hypertexnames=false]{hyperref}
\hypersetup{pdftitle={A Fatou--Bieberbach Definition of the Reals That
 Does Not Come from Exponential Quotients},pdfauthor={Matthew Frank}}
\usepackage[margin=1.15in]{geometry}

\newtheorem{theorem}{Theorem}[section]
\newtheorem{mainthm}{Theorem}

\newtheorem{gthm}{Theorem}

\newtheorem{proposition}[theorem]{Proposition}
\newtheorem{lemma}[theorem]{Lemma}
\newtheorem{corollary}[theorem]{Corollary}
\newtheorem{conjecture}[theorem]{Conjecture}
\theoremstyle{definition}

\newtheorem{remark}[theorem]{Remark}

\newtheorem{question}[theorem]{Question}

\newcommand{\C}{\mathbb C}
\newcommand{\R}{\mathbb R}
\newcommand{\Z}{\mathbb Z}

\newcommand{\bB}{\mathbf B}
\newcommand{\bD}{\mathbf D}
\newcommand{\bE}{\mathbf E}
\newcommand{\bI}{\mathbf I}
\newcommand{\bJ}{\mathbf J}
\newcommand{\bK}{\mathbf K}

\newcommand{\bM}{\mathbf M}
\newcommand{\bN}{\mathbf N}
\newcommand{\bP}{\mathbf P}
\newcommand{\bR}{\mathbf R}
\newcommand{\bS}{\mathbf S}

\newcommand{\bOmega}{\boldsymbol{\Omega}}
\newcommand{\bV}{\mathbf V}

\newcommand{\bX}{\mathbf X}

\newcommand{\bt}{\mathbf t}
\newcommand{\Lexp}{\mathcal L_{\exp}}
\newcommand{\Lsinc}{\mathcal L_{\mathrm{sinc}}}
\newcommand{\LML}{\mathcal L_{\mathrm{ML}}}
\newcommand{\Gm}{G^{\text{--}}}
\newcommand{\arxiv}[1]{\href{https://arxiv.org/abs/#1}{arXiv:#1}}

\title{A Fatou--Bieberbach Definition of the Reals\\
That Does Not Come from Exponential Quotients}
\author{Matthew Frank}
\date{November 22, 2026}

\begin{document}

\maketitle

\begin{abstract}
We define the real line from a Fatou--Bieberbach map, and show that
this definition does not come from exponential quotients.  Let $f$ be
the unique entire function on $\C^2$ with
\[
 f(4x,4y)=4f(x,y)-4f(2y,2x)^2,\qquad f(0,0)=0,\qquad Df(0,0)=(1,0).
\]
With $g(x,y)=f(2y,2x)/2$, the map $(f,g)$ is a biholomorphism from
$\C^2$ onto the basin of attraction of $0$ for the polynomial
automorphism $P(x,y)=(x^2+y/2,x/2)$.  We prove by self-contained
arguments that the open set
$\bS=\{f(z):z\in\C^2,\ f(4z)=4f(z)\}$ satisfies
$\bD(0,\frac34)\subseteq\bS\subseteq\bD(0,\frac54)$.  So
$(\forall n\in\Z)(\exists m\in\Z)\,nx-m\in\bS$ defines the real line,
and $(\C;+,\cdot,f)$ is not quasiminimal, whereas Zilber conjectures
that the complex exponential field is.

We introduce the class of exponential quotients: the entire functions
built from $t$ and constants by addition, multiplication,
exponentiation, and division where the quotient is entire.  We show
that $t\mapsto f(t,0)$ is not an exponential quotient, so $f$ is not
given by any term built from $+$, $\cdot$, $\exp$ and functions such as
$\sin t/t$.  The proof combines two parts of the theory of entire
functions of one variable.  Nevanlinna theory, which Henson and Rubel
used for identities between exponential terms, shows that an
exponential quotient of finite order is a quotient of exponential
polynomials.  The theory of completely regular growth then shows that
such a quotient has completely regular growth, which the dynamics of
$P$ rules out for $f(t,0)$.  Some exponentially definable entire
functions, such as $\sum_k(-t)^k/(2k+1)!=\sin\sqrt t/\sqrt t$, lie
outside the class, and whether terms using them can give $f$ remains
open.

The bounds on $\bS$ and the definition of the reals extend to the maps
$P_{c,d}(x,y)=(x^d+2cy,x/2)$ with $d\geq2$ and $0<|c|<1$, and the
growth results may hold for all such $c$.  We prove that
$t\mapsto f_{c,d}(t,0)$ is not an exponential quotient for all but
countably many $c$.  We picture $\bS$, the real graph and zeros of $f$,
and the growth of $f$ along the real axis; the pictures suggest
approaches to Zilber's conjecture from both sides.
\end{abstract}


\section{Introduction}

Zilber's quasiminimality conjecture, stated in 1997 \cite{ZilberFB}
(see \cite{KirbyAround}), predicts that every subset of $\C$
which is first-order definable in the complex exponential field is
either countable or cocountable, and in particular cannot
be the real line.  The conjecture remains open, and it is natural to ask
how quasiminimality behaves when the complex field is expanded by
other entire functions \cite{Zilber,KirbyAround}.

Bivariate entire functions yield an obstruction to quasiminimality
mentioned already in Zilber's early papers \cite{ZilberFB}: an
attracting basin of a polynomial automorphism of $\C^2$ may be a
Fatou--Bieberbach domain, a proper domain biholomorphic to $\C^2$
\cite{Fatou,Bieberbach,RosayRudin}.  Naming the coordinate functions of
such a biholomorphism makes the domain definable, and when the domain
meets a complex line in a bounded nonempty set, as here, that set is a
definable bounded subset of $\C$ with nonempty interior, which can
therefore define the reals (Remark~\ref{rem:anyFB}). Recently Dembner \cite{Dembner}
showed that a single unary entire function suffices to violate quasiminimality
(i.e.~to define an uncountable set with uncountable complement), using
non-constructive approximation theory to answer a question of Koiran.

This paper has two aims: to present a completely explicit bivariate
entire function which defines the reals, and to show that it does not
come from exponential quotients, a class of functions that we
introduce.  Pictures guided both, and we include them.
Pictures of Fatou--Bieberbach domains exist already: Hayes, Hundemer,
Milliken, and Moulinos describe and draw the real sections of the basins
of Bieberbach's example, whose boundaries are stable manifolds of saddle
points \cite{HHMM}.  What is pictured here instead is the
biholomorphism itself, through its coordinate function $f$ and the
slice $\bS$ that it defines.
A companion paper \cite{FrankII} treats the real dynamics that the
pictures also show: the real zeros of $f$ follow the unstable branch of
the saddle point $q=(\frac34,\frac38)$ of $P$ along a log-periodic
graph, so neither end has an asymptotic direction; a family of flow
lines interpolating the real orbits of $P\circ P$ accumulates on $q$;
and this interpolating flow cannot be extended across the boundary of
the real basin at $q$, unlike that of an explicitly linearized model.
The construction uses the polynomial automorphism
\begin{equation}
 P(x,y)=\left(x^2+\frac{y}{2},\frac{x}{2}\right)
 \label{eq:P-intro}
\end{equation}
In the coordinates $(s,t)=(2y,x)$, $P$ becomes
$(s,t)\mapsto(t,\,t^2+s/4)$, a quadratic complex H\'enon map in the
normal form of Friedland and Milnor \cite{FriedlandMilnor}, with
constant Jacobian determinant $-\frac14$.  Up to swapping the
coordinates, $P$ is also the case $a=\frac12$ of the family
$(x,y)\mapsto(ay,ax+y^2)$ in Example~9.4 of Rosay and
Rudin \cite{RosayRudin}, whose attracting basin they show meets every
complex line in a bounded set.  The central analytic object here
is a single
entire function $f:\C^2\to\C$, uniquely characterized by
\begin{equation}
 \boxed{f(4x,4y)=4f(x,y)-4f(2y,2x)^2}
 \label{eq:f-functional}
\end{equation}
and
\begin{equation}
 f(0,0)=0,\qquad Df(0,0)=(1,0).
 \label{eq:derivative-normalization}
\end{equation}
Equation \eqref{eq:f-functional} is a scaling law: with
$g(x,y)=\frac12f(2y,2x)$, it says that $H=(f,g)$ satisfies
$H(z/4)=Q(H(z))$ for the map $Q=P\circ P$, whose linear part is
division by $4$ (Section~\ref{sec:shears}).
The logical construction uses the definable set
\begin{equation}
 \bS=\{f(z):z\in\C^2,\ f(4z)=4f(z)\}
 \label{eq:S-intro}
\end{equation}
of values of $f$ where the correction term in \eqref{eq:f-functional}
vanishes.  Our first two main results are explicit bounds on $\bS$, and
the definition of the real line that they give.

\begin{mainthm}[Bounds on $\bS$]
\label{thm:bounds}
The set $\bS$ is open, and
\begin{equation}
 \bD\left(0,\frac34\right)\subseteq \bS\subseteq \bD\left(0,\frac54\right).
 \label{eq:S-bounds-intro}
\end{equation}
\end{mainthm}

\begin{mainthm}[Defining the real line]
\label{thm:immediate-nonqm}
The structure $(\C;+,\cdot,f)$ is not quasiminimal, and the
structure $(\C;+,\cdot,f,\Z)$ defines the real line by
\begin{equation}
 x\in\R\quad\Longleftrightarrow\quad
 (\forall n\in\Z)(\exists m\in\Z)\,nx-m\in \bS.
 \label{eq:R-intro}
\end{equation}
\end{mainthm}

This contrasts with the quasiminimality of $(\C;+,\cdot,\Z)$ noted by
Kirby \cite[Section~3]{KirbyAround}.

The third main result separates $f$ from exponential terms.  We
introduce the class of \emph{exponential quotients}: the entire
functions obtained from $t$ and complex constants by $+$, $\cdot$,
$\exp$, and division where the quotient is entire.  The class is
tractable logically, as it is closed under composition with the
functions $E_{1,\beta}$ below, and analytically.  By Nevanlinna theory,
an exponential quotient of finite order is a quotient of exponential
polynomials (Corollary~\ref{cor:polexpent}), and such quotients have
completely regular growth in the sense of Levin and Pfluger
\cite{Levin} (Lemma~\ref{lem:quot-crg}).  Nevanlinna theory entered
logic with Henson and Rubel \cite{HensonRubel}, who used it on
polydiscs in several variables for identities between exponential
terms; their sums $\sum_ka_ke^{b_k}$ are central here too, in one
variable.  Boxall's case of quasiminimality \cite{Boxall} rests on
their theorem, extended to terms with constants.

The function $t\mapsto f(t,0)$ does not have completely regular growth
(Theorem~\ref{thm:crg}): such growth would make the backward escape
rate of $H(t,0)$ homogeneous in $t$, which the threefold symmetry of
$f$ forbids, because that escape rate is harmonic wherever it is
positive.

We write $\Lsinc$ for the language with complex constants, $+$,
$\cdot$, and the Mittag-Leffler functions
$E_{1,\beta}(t)=\sum_kt^k/(k+\beta-1)!$, $\beta=1,2,3,\ldots$.  Like
$\Lexp$, it is named after one member: it contains $\exp=E_{1,1}$, and
$\operatorname{sinc}(t)=(\sin t)/t=e^{-it}E_{1,2}(2it)$ is its most
familiar new function.  Similarly, $\LML$ has all the
Mittag-Leffler functions $E_{\alpha,\beta}$ with $\alpha,\beta$
positive integers (Section~\ref{sec:definability}).

\begin{mainthm}[Growth and exponential quotients]
\label{thm:notterm}
The function $t\mapsto f(t,0)$ does not have completely regular
growth, and it is not an exponential quotient.  So $f$ is not given by
any $\Lsinc$-term in $x$ and $y$.
\end{mainthm}

Each $E_{1,\beta}$, such as $E_{1,3}(t)=(e^t-1-t)/t^2$, is an
exponential quotient, so every unary $\Lsinc$-term defines one.  So
Theorem~\ref{thm:notterm} excludes quotients like $\operatorname{sinc}t$
and compositions like $\exp(\operatorname{sinc}t)$.  Conversely, every
unary $\Lsinc$-term of finite positive order has completely regular
growth (Proposition~\ref{prop:terms-crg}).

Theorems~\ref{thm:bounds} and~\ref{thm:immediate-nonqm} hold, with
the same proofs, for the H\'enon maps
$P_{c,d}(x,y)=(x^d+2cy,x/2)$ with $d\geq2$ and $0<|c|<1$: the
corresponding set $\bS_{c,d}$ lies
between the discs of radii $(1\mp|c|)^{1/(d-1)}$
(Theorems~\ref{thm:bounds-d} and~\ref{thm:R-d}).
The function $t\mapsto f_{c,d}(t,0)$ has order exactly $\rho$,
where $|c|^\rho=1/d^2$ (Proposition~\ref{prop:order-cd}), and
Theorem~\ref{thm:notterm} extends to
Theorem~\ref{thm:notterm-d}: when $\arg c/2\pi$ is irrational, or
$\rho<(d^2-1)/2$, $t\mapsto f_{c,d}(t,0)$ does not have completely
regular growth and is not an exponential quotient.  When $\rho$ is not
an integer, the second conclusion holds for every $c$
(Proposition~\ref{prop:nonint-cd}).

\begin{figure}[p]
\centering
\label{guide}
\begin{tikzpicture}[x=1cm,y=1cm,font=\footnotesize,
 box/.style={draw,rounded corners=2pt,align=center,
  minimum width=4.1cm,minimum height=1.05cm,text width=3.9cm},
 main/.style={box,very thick,minimum height=1.45cm},
 dfn/.style={fill=violet!6},
 pic/.style={fill=gray!8,text width=4.1cm,minimum width=4.3cm},
 grw/.style={fill=teal!8},
 arr/.style={->,>=stealth},xarr/.style={arr,densely dashed}]
\node[box,pic,text width=7.4cm,minimum width=7.6cm] (top) at (4.9,1.9)
 {Sections~\ref{sec:uniqueness}--\ref{sec:existence}\\
 $f$ exists and is unique};
\node (h1) at (0,0.95) {\emph{Definability}};
\node (h2) at (4.9,0.95) {\emph{Pictured properties}};
\node (h3) at (9.8,0.95) {\emph{Regular growth}};
\node[box,dfn] (d1) at (0,0)
 {Section~\ref{sec:bounds-proof}\\ slice, attraction, escape};
\node[main,dfn] (d2) at (0,-1.8)
 {Theorems~\ref{thm:bounds}, \ref{thm:bounds-d},\\ bounds on $\bS$\\
 \S\ref{sec:bounds-proof}; Figure~\ref{fig:S}};
\node[main,dfn] (d3) at (0,-3.6)
 {Theorems~\ref{thm:immediate-nonqm}, \ref{thm:R-d},\\ defining $\R$\\
 \S\ref{sec:defR}; Figure~\ref{fig:R}};
\node[box,pic] (p1) at (4.9,0)
 {Sections~\ref{sec:shears}--\ref{sec:formulas}\\
 Figure~\ref{fig:contour}; shears, real values};
\node[box,pic] (p2) at (4.9,-1.8)
 {Section~\ref{sec:computations}\\
 Figures~\ref{fig:contour}--\ref{fig:growth}; computation};
\node[box,pic] (p3) at (4.9,-3.6)
 {Sections~\ref{sec:real-segment}--\ref{sec:topology}\\
 real segment, topology of $\bS$};
\node[box,grw] (g1) at (9.8,0)
 {Section~\ref{sec:symmetry}\\ symmetry, order};
\node[box,grw] (g2) at (9.8,-1.8)
 {Section~\ref{sec:growth}\\ Figure~\ref{fig:growth}; growth
 \cite{BedfordSmillieI}};
\node[main,grw] (g3) at (9.8,-3.6)
 {Theorems~\ref{thm:notterm}, \ref{thm:notterm-d},\\ exponential
 quotients\\ \S\S\ref{sec:notterm}--\ref{sec:Cd}; \cite{Brownawell,HITW15}};
\node[box,pic,text width=7.4cm,minimum width=7.6cm] (z) at (4.9,-5.4)
 {Section~\ref{sec:prospects}: quasiminimality, defining $\R$
 with $\exp$};
\draw[arr] (top.west) -| (h1.north);
\draw[arr] (top) -- (h2);
\draw[arr] (top.east) -| (h3.north);
\foreach \c/\h in {d/h1,p/h2,g/h3}{\draw[arr] (\h) -- (\c1);}
\foreach \c in {d,p,g}{
 \draw[arr] (\c1) -- (\c2); \draw[arr] (\c2) -- (\c3);}
\draw[arr] (d3.south) |- (z.west);
\draw[arr] (p3) -- (z);
\draw[arr] (g3.south) |- (z.east);
\draw[xarr] (d2.east) -- (p2.west);
\draw[xarr] (d2.east) ++(0,-0.3) -- ++(0.4,0) |- (p3.west);
\draw[xarr] (g1.west) -- ++(-0.45,0) |- ([yshift=0.25cm]p3.east);
\end{tikzpicture}

\vspace{2.5\baselineskip}
\small
\begin{tabular}{@{}p{2.5cm}p{5.1cm}
 >{\raggedright\arraybackslash}p{5.6cm}@{}}
\toprule
Letters & Use & Main examples\\
\midrule
Blackboard bold & number systems & $\C$, $\R$, $\Z$\\
Bold capitals & subsets of $\C$ or $\C^2$,\newline
 \emph{and} rings of functions &
 $\bB$, $\bS$, $\bK^\pm$, $\bV_f$, $\bOmega=\bB\cap\R^2$\newline
 $\bP_\rho\subseteq\bP$, $\bM_\rho$\\
Roman capitals & maps of $\C^2$, including matrices,\newline
 \emph{and} well-known functions &
 $H=(f,g)$, $K$, $M$, $P$, $Q=P\circ P$, $T$\newline
 $A$, $E_{\alpha,\beta}$, $\Gm$, $M_H(r)$, $T(r,\cdot)$\\
$\Phi$, $\Psi$ & numerator and denominator & $h=\Phi/\Psi$\\
Script capitals & languages & $\Lexp\subseteq\Lsinc\subseteq\LML$\\
\midrule
$a$--$c$ & complex constants and functions & $a_k$, $b_k$, $c$\\
$d$, $j$--$n$ & integers & $d$ (degree), $k$, $m$, $n$\\
$f$--$h$ & complex functions & $f$, $f_0$, $f_{c,d}$, $f_E$, $g$\\
$p$, $q$, $z$ & points of $\C^2$ & $p\in\bB$, $q=(\frac34,\frac38)$,
 $z=K(p)$\\
$r$--$y$ & elements of $\C$ & $t$, $(u,v)=K(0,2w)$, $w\in\bS$, $x$,
 $y$\\
Bold lower case & terms & $\bt(x,\bar y)$, $\bt_1$, $\bt_2$\\
\midrule
$\alpha$--$\varepsilon$, $\kappa$--$\mu$, $\rho$ & real constants &
 $\varepsilon$, $\kappa$, $\lambda_u$, $\rho$ (order)\\
$\zeta$--$\iota$, $\nu$, $\xi$ & real functions and variables &
 $\zeta$, $\theta=\log_4x$, $\iota$ (indicators), $\nu$\\
$\sigma$--$\upsilon$ & maps of $\C^2$ of finite order &
 $\sigma(x,y)=(\omega x,\omega^2y)$, $\sigma_d$\\
$\varphi$--$\omega$ & angles and roots of unity &
 $\varphi$, $\omega=e^{2\pi i/3}$\\
\bottomrule
\end{tabular}
\par\medskip
{\normalsize Diagram of Dependencies and Table of Notations\par}
\end{figure}

We conjecture the same for $\LML$-terms, which may use all the
$E_{\alpha,\beta}$, such as
$E_{2,2}(-t)=\sum_k(-t)^k/(2k+1)!=\sin\sqrt t/\sqrt t$, which is entire
although its square-root expression is not obviously so
(Conjecture~\ref{conj:ML}), and prove
it when they are applied to monomials (Corollary~\ref{cor:monomial}).
The
definability and growth results come from the same automorphism $P$,
but from opposite ends of its dynamics: the definition of $\R$ from its
forward dynamics, through the attracting basin, and the growth
obstruction from its backward dynamics, through the Green function
$\Gm$ and the symmetry $P\circ\sigma=\sigma^2\circ P$, where
$\sigma(x,y)=(\omega x,\omega^2y)$; on the line $y=0$, $\sigma$ is
multiplication by $\omega$.  All three main theorems have proofs
without computation; a certified computation shows how inhomogeneous
the escape rate is.

The results serve three purposes: the definability results
(Theorems~\ref{thm:bounds} and~\ref{thm:immediate-nonqm}), the
growth results
(Theorem~\ref{thm:notterm}), and the properties visible in the
figures.  The growth results need the most machinery, recalled in
Section~\ref{sec:regular}, where completely regular growth is
defined; the Mittag-Leffler functions are defined in
Section~\ref{sec:definability}.  The diagram on page~\pageref{guide} shows how the results
depend on each other and which sections serve which.

The proofs of Proposition~\ref{thm:A}, of
Theorems~\ref{thm:bounds} and~\ref{thm:immediate-nonqm} and their
generalizations \ref{thm:bounds-d} and~\ref{thm:R-d}, and of the
pictured properties are self-contained.  Theorems~\ref{thm:notterm}
and~\ref{thm:notterm-d} use, in addition, standard facts on the Green
function of H\'enon
maps \cite{BedfordSmillieI}, Borel's theorem \cite{Brownawell}, and the
completely regular growth of exponential polynomials
\cite{Levin,HITW15}.  The other references are background or points of
comparison.

\subsection*{Notation}

The table on page~\pageref{guide} gives the conventions for letters used
throughout.  Objects attached to the maps $P_{c,d}$ of
Section~\ref{sec:Pcd} carry the subscript $c,d$; without it, a
symbol refers to $c=\frac14$ and $d=2$.  The constants $e$,
$i=\sqrt{-1}$ and $\pi$ have their usual meanings, and $1$ denotes the
identity matrix.


\section{The construction and the pictures}
\label{sec:pictures}

The linear part of $P$ is
\begin{equation}
 M(x,y)=DP(0)(x,y)=\left(\frac{y}{2},\frac{x}{2}\right).
 \label{eq:M}
\end{equation}
Then $M^2=\frac14\cdot1$, so the eigenvalues of $M$ are $1/2$ and $-1/2$, with
eigenlines $y=x$ and $y=-x$, and the origin is an attracting fixed
point of $P$.  Moreover $P=M\circ T$ with the shear
$T(x,y)=(x,y+2x^2)$, and $T$ fixes the axis $x=0$, so
$P(0,y)=M(0,y)=(y/2,0)$.  The map $Q=P\circ P$ has the scalar linear
part $M^2=\frac14\cdot1$.

\begin{proposition}[Existence and uniqueness]
\label{thm:A}
There is a unique entire function $f:\C^2\to\C$ satisfying
\eqref{eq:f-functional} and \eqref{eq:derivative-normalization}.
Every Taylor coefficient of $f$ is obtained by a finite rational
recursion from the preceding coefficients.  The map
$H=(f,g)$, with $g(x,y)=\frac12f(2y,2x)$, is a biholomorphism from
$\C^2$ onto the attracting basin of the origin under $P$.  It satisfies
$P\circ H=H\circ M$ and $H(z/4)=Q(H(z))$, and $H(z)$ is the limit of
$Q^{-n}(z/4^n)$, uniformly on compact sets, with error $O(4^{-n})$.
\end{proposition}

The proof occupies Section~\ref{sec:linearizer}.  The first few terms
of $f$ are
\begin{equation}
 f(x,y)=x-\frac{4}{3}y^2+\frac{64}{45}x^2y-\frac{256}{567}x^4
 -\frac{2048}{2835}xy^3+O(|(x,y)|^5).
 \label{eq:taylor-start}
\end{equation}

\begin{figure}[p]
\centering
\includegraphics[width=\textwidth,height=0.82\textheight,%
 keepaspectratio]{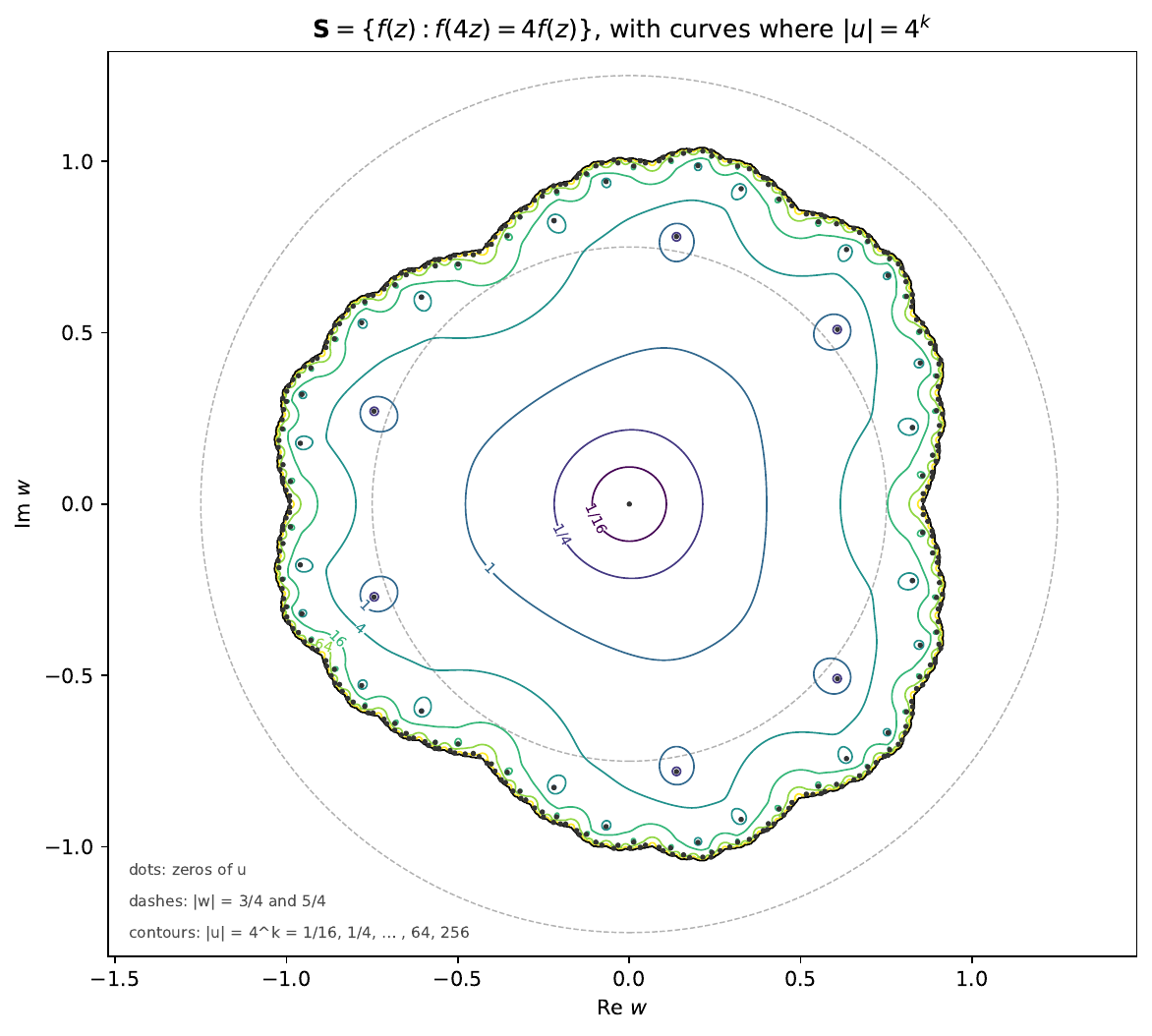}
\caption{The set $\bS$, with the circles of
radii $3/4$ and $5/4$ from Theorem~\ref{thm:bounds}; numerically,
the boundary of $\bS$ lies in $0.857\leq|w|\leq1.063$.
Each $w\in \bS$ is $f(v/2,u/2)$ for exactly one zero $(u,v)$ of $f$.
The curves are $|u|=4^k$, $k=-2,\ldots,4$,
with small loops around the dots showing zeros of $u$.}
\label{fig:S}
\end{figure}

By \eqref{eq:S-intro}, $\bS$ is definable without parameters in
$(\C;+,\cdot,f)$.  By \eqref{eq:f-functional}, $f(4x,4y)=4f(x,y)$
exactly when $f(2y,2x)=0$, so, putting $(u,v)=(2y,2x)$,
\begin{equation}
 \bS=\{f(x,y):f(2y,2x)=0\}=\{f(v/2,u/2):f(u,v)=0\}.
 \label{eq:S-def}
\end{equation}
The figures use the last description.  In
Section~\ref{sec:estimates} we show that $\bS$ is a slice of the basin,
that it is open, and that each $w\in \bS$ comes from exactly one zero
$(u,v)$ of $f$.  Thus $\bS$ is both a slice of a
Fatou--Bieberbach domain and a parametrization of the zero curve of
$f$, and $u$ and $v$ are holomorphic functions on $\bS$.  The set $\bS$ is
invariant under complex conjugation and under rotation by $2\pi/3$
(\eqref{eq:S-symmetry} in Section~\ref{sec:symmetry}), so
Figure~\ref{fig:S} has sixfold symmetry.

\begin{figure}[p]
\centering
\includegraphics[width=\textwidth,height=0.82\textheight,%
 keepaspectratio]{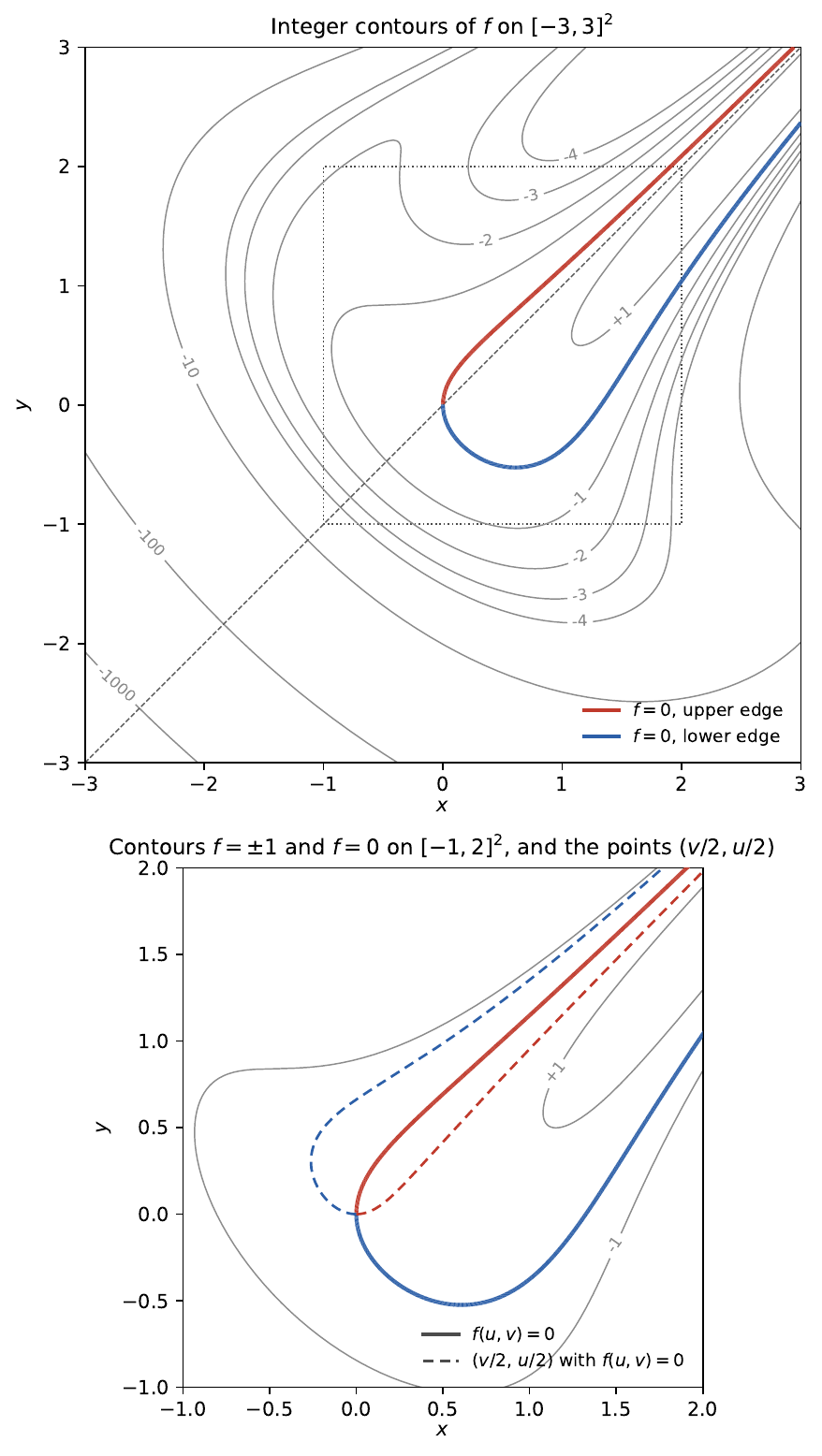}
\caption{Top: the contours $f=+1,0, -1,-2,-3,-4,-10,-100,-1000$ on
$[-3,3]^2$, with the real zero curve in red and blue.
The red upper edge has the zeros $(x,y)$ with $0<f(y/2,x/2)<0.8566$,
and the blue lower edge has those with $-0.9903<f(y/2,x/2)<0$.
The dotted square is shown in detail in the lower panel, and the
dashed diagonal is $y=x$.
Bottom: on $[-1,2]^2$, the contours $f=+1,0,-1$, and a dashed line for
the real points $z$ with $f(4z)=4f(z)$, which are the points
$(v/2,u/2)$ for the real zeros $(u,v)$ of $f$.  Numerically, the red
and blue edges are not asymptotic to $y=x$ but oscillate about it,
with $y/x-1$ of size about $1.3\cdot10^{-4}$.}
\label{fig:contour}
\end{figure}

The region $\{f>0\}\cap\R^2$ lies in the half-plane $x>0$.  This is
visible in Figure~\ref{fig:contour} and follows from
Corollary~\ref{cor:series}:
\begin{equation*}
 f(x,y)=x-\sum_{j\geq1}4^jf\Bigl(\frac{2y}{4^j},\frac{2x}{4^j}\Bigr)^2.
\end{equation*}
For real $(x,y)$ every term of the sum is a square, and therefore
$f(x,y)<x$ away from the origin. Near the origin, the region $f>0$ is
tangent to the parabola $x=4y^2/3$, by \eqref{eq:taylor-start}.
Further out the region follows the eigenline $y=x$ of $M$, with rapidly
shrinking width.  In the window shown, $f$ stays below about
$1.85$, but higher $x$ and $y$ have values of $f$ close to $3.444$,
numerically the supremum of $f$ on $\R^2$.
Elsewhere $f$ is negative, and it decreases rapidly to the left.
On both sides of the region $f>0$, $f$ also has families of ridges that
recur at every factor $4$ and accumulate on the line $y=x$; their
beginnings are visible near $(-0.5,2)$ and $(3,-1.5)$.

The lower panel of Figure~\ref{fig:contour} shows the real zero curve
again, together with the real points $z$ with $f(4z)=4f(z)$, which are
the points $(v/2,u/2)$ for its zeros $(u,v)$. The values
of $f$ along this second curve are the real segment $(-0.9903,0.8566)$ of
$\bS$, which stay between the contours $f=-1$ and $f=1$.


\section{Properties of \texorpdfstring{$f$}{f}}
\label{sec:linearizer}

This section proves Proposition~\ref{thm:A} and other properties of
$f$ as an analytic function.  Sections~\ref{sec:uniqueness}
and~\ref{sec:existence} are used throughout the paper.
Sections~\ref{sec:shears} and~\ref{sec:formulas} mainly justify the
computations behind the pictures, and Section~\ref{sec:symmetry} serves mainly
Theorem~\ref{thm:notterm}.  We first determine the Taylor series,
then construct $H$ as the inverse of an explicit linearization of the
basin of $Q=P\circ P$, deduce that $H$ is a limit of shears, and
derive further properties of $f$.  Section~\ref{sec:Pcd} carries the
construction over to the maps $P_{c,d}$ of the generalized theorems.

\subsection{Uniqueness via Taylor coefficients}
\label{sec:uniqueness}

The functional equation \eqref{eq:f-functional} may be written as
\begin{equation}
 f(4z)=4f(z)-4f(M^{-1}z)^2,
 \label{eq:f-functional-cd}
\end{equation}
where $M^{-1}(x,y)=(2y,2x)$.  For a power series
$f=\sum a_{j,k}x^jy^k$, let $f^{(n)}$ be its homogeneous part
of degree $n$.

\begin{proposition}[Recursive Taylor coefficients]
\label{prop:coefficient-recursion}
A power series $f$ with $f(0,0)=0$ and $Df(0,0)=(1,0)$ satisfies
\eqref{eq:f-functional-cd} if and only if, for every $n\geq2$,
\begin{equation}
 a_{j,k}(1-4^{n-1})=\bigl[f(2y,2x)^2\bigr]_{j,k},
 \qquad j+k=n,
 \label{eq:scalar-recursion}
\end{equation}
where $[\,\cdot\,]_{j,k}$ denotes the coefficient of $x^jy^k$.
The factor $1-4^{n-1}$ does not vanish when $n\geq2$, so there is
exactly one such power series, and its coefficients are rational.
\end{proposition}

\begin{proof}
The monomial $a_{j,k}x^jy^k$ of degree $n$ contributes
$4^na_{j,k}x^jy^k$ to $f(4z)$.  Comparing coefficients in
\eqref{eq:f-functional-cd} gives
$4^na_{j,k}=4a_{j,k}-4[f(M^{-1}z)^2]_{j,k}$, which is
\eqref{eq:scalar-recursion} in degree $n\geq2$.  In degree $1$
the equation is an identity, since $f(M^{-1}z)^2$ has no linear
terms.  The right-hand side in degree $n$ involves only
$f^{(m)}$ with $m\leq n-1$, so the recursion is finite.
\end{proof}

\begin{corollary}[Uniqueness]
\label{cor:analytic-uniqueness}
There is at most one entire function $f$ satisfying
\eqref{eq:f-functional-cd}, $f(0,0)=0$ and $Df(0,0)=(1,0)$.
\end{corollary}

\begin{proof}
Two such functions have the same Taylor series at the origin,
so they agree by the identity theorem.
\end{proof}

\subsection{Existence via the basin of \texorpdfstring{$Q$}{Q}}
\label{sec:existence}

Let
\begin{equation}
 \bB=\{p\in\C^2:P^n(p)\to0\}
 \label{eq:basin}
\end{equation}
be the attracting basin of the origin.  It is also the basin of
$Q=P\circ P$, whose linear part is $\frac14 1$:
\begin{equation}
 Q(x,y)=\Bigl(\frac x4+(x^2+\frac y2)^2,\ \frac y4+\frac{x^2}2\Bigr).
 \label{eq:Q}
\end{equation}

\begin{proposition}[Linearizing the basin]
\label{prop:global-linearization}
The limit
\begin{equation}
 K(p)=\lim_{n\to\infty}4^nQ^n(p)\qquad(p\in\bB)
 \label{eq:K-Q}
\end{equation}
exists locally uniformly on $\bB$, and $K$ is a biholomorphism
of $\bB$ onto $\C^2$ with $K\circ Q=K/4$,
$K\circ P=M\circ K$, $K(p)=p+O(|p|^2)$, and
$\det DK\equiv1$.  Moreover, $K$ is the only holomorphic map
$L:\bB\to\C^2$ with $L\circ Q=L/4$ and
$L(p)=p+O(|p|^2)$.
\end{proposition}

\begin{proof}
As $Q(p)-p/4$ has no terms of degree less than $2$, there
are $\kappa_0>0$ and $r\in(0,1]$ with
$|Q(p)-p/4|\leq\kappa_0|p|^2$ for $|p|\leq1$ and
$\kappa=1/4+\kappa_0r$ satisfying $\kappa^2<1/4$.
Then $|Q(p)|\leq\kappa|p|$ for $|p|\leq r$, so $Q$ maps this
ball into itself.  Since $\bB$ is open, every compact subset of
$\bB$ is mapped into the ball by some $Q^m$.  Consecutive terms
of \eqref{eq:K-Q} differ by
$4^{n+1}(Q(Q^np)-Q^np/4)=O(4^n\kappa^{2n})$,
uniformly on compact sets, so the limit exists locally uniformly,
$K$ is holomorphic, and $K(p)=p+O(|p|^2)$; clearly
$K\circ Q=K/4$.  If $L$ is as in the last statement, then
$L(p)=4^nL(Q^np)=4^nQ^n(p)+O(4^n|Q^n(p)|^2)\to K(p)$.
As $P$ commutes with $Q$ and preserves $\bB$, the map
$L=M^{-1}\circ K\circ P$ has $L\circ Q=L/4$ and, since
$DP(0)=M$, $L(p)=p+O(|p|^2)$; so $K\circ P=M\circ K$.
Since $\det DQ\equiv1/16$, $K\circ Q=K/4$ gives
$\det DK(Qp)=\det DK(p)$, so
$\det DK(p)=\lim\det DK(Q^np)=1$.

By the inverse function theorem $K$ is injective on a neighborhood
$\bN$ of $0$, and $K(\bN)$ contains a neighborhood of $0$.  If
$K(p)=K(p')$, then $K(Q^np)=4^{-n}K(p)=K(Q^np')$, and for large
$n$ both $Q^np$ and $Q^np'$ lie in $\bN$, so $p=p'$.  If
$z\in\C^2$, then $4^{-n}z=K(p)$ for some $p\in\bN$ and large
$n$, and $z=4^nK(p)=K(Q^{-n}p)$ with $Q^{-n}p\in\bB$.
\end{proof}

Write $H=(f,g)=K^{-1}:\C^2\to\bB$.  Then $H$ is entire,
$H(z)=z+O(|z|^2)$, $\det DH\equiv1$,
$H(z/4)=Q(H(z))$, and $P\circ H=H\circ M$.  The two
coordinates of the last equation read
\begin{equation*}
 f(z)^2+\frac12g(z)=f(Mz),\qquad
 \frac{f(z)}2=g(Mz).
\end{equation*}
The second gives $g(z)=\frac12f(M^{-1}z)$.
Substituting into the first and replacing $z$ by $M^{-1}z$,
with $M^{-2}z=4z$, gives \eqref{eq:f-functional-cd},
and $H(z)=z+O(|z|^2)$ gives
\eqref{eq:derivative-normalization}.

By \eqref{eq:f-functional-cd}, $f(4z)=4f(z)$ exactly when
$g(z)=0$.  So the curve
\begin{equation*}
 \bV_g=\{z\in\C^2:f(4z)=4f(z)\}=\{g=0\}
 =H^{-1}(\C\times\{0\})
\end{equation*}
has $f(\bV_g)=\bS$; and $f$ is injective on $\bV_g$,
since $H$ is.  The zero set of $f$ is $\bV_f=M^{-1}\bV_g$.

Since $P^n=H\circ M^n\circ K$ and $M^2=\frac14 1$, also
$M^{-n}P^n(p)=K(p)+O(2^{-n})$, and as $P=M\circ T$,
consecutive terms differ by $M^{-n}(T-1)P^n(p)$.  So, with
$P^n(p)=(x_n,y_n)$,
\begin{equation}
 K(p)=\lim_{n\to\infty}M^{-n}P^n(p)
 =p+\sum_{n\geq0}M^{-n}(0,2x_n^2),
 \label{eq:K-limit}
\end{equation}

\begin{remark}[Orbits]
\label{rem:orbits}
For $z\in\C^2$ put $x_n=f(M^nz)$, $n\in\Z$.  By
$g(z)=\frac12f(M^{-1}z)$, $H(M^nz)=(x_n,x_{n-1}/2)$,
and $P\circ H=H\circ M$ gives
\begin{equation*}
 x_{n+1}=x_n^2+\frac14x_{n-1},
\end{equation*}
so $H$ carries $M$-orbits to $P$-orbits; this is the recurrence
\eqref{eq:x-recurrence} used in Lemma~\ref{lem:horizontal-attraction}.
\end{remark}

\subsection{\texorpdfstring{$H$}{H} as a limit of shears}
\label{sec:shears}

The inverse of $P=M\circ T$ is
\begin{equation}
 P^{-1}(x,y)=\left(2y,2x-8y^2\right)=T^{-1}\circ M^{-1},
 \label{eq:P-inverse}
\end{equation}
and $P\circ H=H\circ M$ is equivalent to $H\circ M^{-1}=P^{-1}\circ H$.
By $H(z/4)=Q(H(z))$, $H$ is the Poincar\'e function of the polynomial
automorphism
$Q^{-1}$ at its repelling fixed point $0$, whose multiplier is the
scalar $4$:
\begin{equation}
 H(4z)=Q^{-1}(H(z)),\qquad
 Q^{-1}(x,y)=4\bigl(x-4y^2,\ y-8(x-4y^2)^2\bigr).
 \label{eq:poincare}
\end{equation}
Compare Poincar\'e's one-variable functions \cite{Poincare}.  Since
$g(z)=\frac12f(M^{-1}z)$, the first coordinate of \eqref{eq:poincare}
reads $f(4z)=4f(z)-4f(M^{-1}z)^2$, which is the functional equation
\eqref{eq:f-functional} itself, and the curve $\bV_g$ of
Section~\ref{sec:existence} is $\{z\in\C^2:f(4z)=4f(z)\}$.

The inverse map is approached by compositions of the shears
\begin{equation}
 T_{2j}(x,y)=(x,\,y+2x^2/4^{j}),\qquad
 T_{2j+1}(x,y)=(x+y^2/4^{j},\,y),
 \label{eq:shears}
\end{equation}
each with Jacobian determinant $1$; note $T_0=T$.  By
\eqref{eq:poincare}, $Q^{-1}(z/4)=T_0^{-1}\circ T_1^{-1}(z)$, and
$4^jT_k^{-1}(z/4^j)=T_{k+2j}^{-1}(z)$, so by induction
\begin{equation*}
 Q^{-n}(z/4^n)=T_0^{-1}\circ T_1^{-1}\circ\cdots\circ T_{2n-1}^{-1}(z).
\end{equation*}

\begin{corollary}[Shear product]
\label{prop:shears}
The shear products
$T_0^{-1}\circ\cdots\circ T_{2n-1}^{-1}(z)=Q^{-n}(z/4^n)$
converge to $H(z)$ uniformly on compact subsets of $\C^2$, with
\begin{equation}
 \bigl|H(z)-Q^{-n}(z/4^n)\bigr|=O(4^{-n}).
 \label{eq:backward-limit}
\end{equation}
\end{corollary}

\begin{proof}
By \eqref{eq:poincare}, $Q^{-n}=H\circ4^n\circ K$ on $\bB$.
For $z$ in a compact set and $n$ large, $z/4^n\in\bB$ and
$4^nK(z/4^n)=z+4^nO(4^{-2n})=z+O(4^{-n})$.  Since $H$ is Lipschitz on
compact sets, $Q^{-n}(z/4^n)=H(z)+O(4^{-n})$.
\end{proof}

\begin{proof}[Proof of Proposition~\ref{thm:A}]
Existence and the limit formula are
Proposition~\ref{prop:global-linearization} and
Corollary~\ref{prop:shears}, uniqueness is
Corollary~\ref{cor:analytic-uniqueness}, and the rational recursion is
Proposition~\ref{prop:coefficient-recursion}.
\end{proof}

The existence of such a biholomorphism is the classical Fatou--Bieberbach
phenomenon \cite{Fatou,Bieberbach,RosayRudin}.
Since the eigenvalues $\pm\frac12$ of $M$ satisfy $|\lambda|^2<|\lambda'|$,
the limit \eqref{eq:K-limit} is the map that Rosay and Rudin construct in
\cite[Theorem~9.1]{RosayRudin}; Proposition~\ref{prop:global-linearization}
makes their construction explicit for $P$, and
Corollary~\ref{prop:shears} does the same for its inverse.

The maps $Q^s=H\circ4^{-s}\circ K$, $s\in\R$, form a flow on $\bB$,
holomorphic in the point and real-analytic in $s$, with $Q^1=Q$,
interpolating the iterates of $Q$.  We write $\bOmega=\bB\cap\R^2$
for the real basin.

\subsection{Real values and inequalities}
\label{sec:formulas}

\begin{remark}[Real values]
\label{rem:real}
Each shear $T_k$ is real on $\R^2$, and hence so is $H$, by
Corollary~\ref{prop:shears}.  Likewise
$K=H^{-1}$ is real on $\bOmega$, by \eqref{eq:K-limit}.  So
$H$ restricts to a real-analytic diffeomorphism of $\R^2$ onto
$\bOmega$, which is therefore connected and
simply connected.  This is special to real maps: a Fatou--Bieberbach
biholomorphism need not take real values on real inputs.  It is what
makes the real graph of $f$ in Figure~\ref{fig:contour} a picture of
the biholomorphism itself.
\end{remark}

\begin{corollary}[Series and sign]
\label{cor:series}
For all $(x,y)\in\C^2$,
\begin{equation}
 f(x,y)=x-\sum_{j\geq1}4^jf\Bigl(\frac{2y}{4^j},\frac{2x}{4^j}\Bigr)^2,
 \label{eq:series}
\end{equation}
the series converging locally uniformly.  Moreover, $f(x,y)<x$ for all
real $(x,y)\neq(0,0)$.
\end{corollary}

\begin{proof}
Write $t_j=4^jf(x/4^j,y/4^j)$.  Multiplying \eqref{eq:f-functional}
at $(x/4^j,y/4^j)$ by $4^{j-1}$ gives
$t_{j-1}=t_j-4^jf(2y/4^j,2x/4^j)^2$, and summing over $1\leq j\leq n$,
\begin{equation*}
 f(x,y)=t_n-\sum_{j=1}^n4^jf\Bigl(\frac{2y}{4^j},\frac{2x}{4^j}\Bigr)^2,
\end{equation*}
with $t_n\to x$ by \eqref{eq:derivative-normalization}.  This is
\eqref{eq:series}, and the terms are $O(|(x,y)|^2/4^j)$.  For real $(x,y)$
every term of the series is nonnegative.  If all vanished, then
$f(2y/4^j,2x/4^j)=0$ for all $j$; since $f(a,b)=a+O(|(a,b)|^2)$,
multiplying by $4^j$ and letting $j\to\infty$ gives $y=0$.  But then
$f(0,2x/4^j)=-\frac43(2x/4^j)^2+O(4^{-3j})$ is nonzero for large $j$
unless $x=0$.
\end{proof}

\subsection{Complex symmetries and order}
\label{sec:symmetry}

\begin{proposition}[Threefold symmetry]
\label{prop:symmetry}
Let $\omega=e^{2\pi i/3}$ and $\sigma(x,y)=(\omega x,\omega^2y)$.  Then
\begin{equation}
 f\circ\sigma=\omega f,\qquad H\circ\sigma=\sigma\circ H.
 \label{eq:symmetry}
\end{equation}
In particular, every monomial $x^jy^k$ occurring in $f$ has
$j+2k\equiv1\pmod 3$.
\end{proposition}

\begin{proof}
A direct computation gives $P\circ\sigma=\sigma^2\circ P$, so
$Q$ commutes with $\sigma$, and $\sigma(\bB)=\bB$.  As $\sigma$ is
linear, $\sigma^{-1}\circ K\circ\sigma$ has the properties that
characterize $K$ in Proposition~\ref{prop:global-linearization}, so
$K\circ\sigma=\sigma\circ K$, that is, $H\circ\sigma=\sigma\circ H$.
Its first coordinate is $f\circ\sigma=\omega f$, which is the monomial
condition.
\end{proof}

Since $\sigma$ preserves $\C\times\{0\}$, the curve
$\bV_g=H^{-1}(\C\times\{0\})$ is $\sigma$-invariant; since $H$ is real on
$\R^2$, $\bV_g$ is also invariant under complex conjugation.  Hence
\begin{equation}
 \omega \bS=\bS,\qquad \overline \bS=\bS.
 \label{eq:S-symmetry}
\end{equation}
Since $M^{-1}\circ\sigma=\sigma^2\circ M^{-1}$, the zero set
$\bV_f=M^{-1}\bV_g$ of $f$ is $\sigma^2$-invariant.

\begin{corollary}[Order]
\label{cor:order}
The function $f$ has order exactly $1$ and finite positive type.  More
precisely, in the maximum norm, $\log\max_{|z|\leq r}|f(z)|=O(r)$, and
$|f(-r,-r)|>4^{r-1}$ for $r=2^k$, $k\geq0$.
\end{corollary}

\begin{proof}
In the maximum norm, $|Q^{-1}(p)|\leq\kappa_0\max(1,|p|)^4$ for a constant
$\kappa_0$, by \eqref{eq:poincare}.  If
$M_H(r)=\max(1,\max_{|z|\leq r}|H(z)|)$, then $H(4z)=Q^{-1}(H(z))$
gives $M_H(4r)\leq\kappa_0M_H(r)^4$, from which $\log M_H(r)=O(r)$
follows.
This is the upper bound.

For the lower bound, note that for real $(x,y)$ every term of
\eqref{eq:series} is nonnegative, so keeping only the term $j=1$ gives
$f(x,y)\leq x-4f(y/2,x/2)^2$.  Let $\zeta(t)=-4f(-t,-t)$ for $t>0$.
Taking $(x,y)=(-2t,-2t)$ gives $\zeta(2t)\geq8t+\zeta(t)^2>\zeta(t)^2$.  By
Corollary~\ref{cor:series}, $f(-1,-1)<-1$, so $\zeta(1)>4$, and by
induction $\zeta(2^k)>4^{2^k}$, that is, $|f(-2^k,-2^k)|>4^{2^k-1}$.
\end{proof}

\subsection{The maps \texorpdfstring{$P_{c,d}$}{P(c,d)}}
\label{sec:Pcd}

The constructions of Sections~\ref{sec:uniqueness},
\ref{sec:existence} and~\ref{sec:symmetry} apply to the H\'enon maps
\begin{equation}
 P_{c,d}(x,y)=\bigl(x^d+2cy,\ x/2\bigr),\qquad d\geq2,\quad
 0<|c|<1,
 \tag{\ref*{eq:P-intro}$^d$}\label{eq:P-d}
\end{equation}
of which $P$ is the case $c=\frac14$, $d=2$.  Objects built from
$P_{c,d}$ carry the subscript $c,d$, and the superscript $d$ on an
equation number marks the counterpart of that equation, not a power.
The linear part of $P_{c,d}$ at $0$ is
\begin{equation}
 M_c(x,y)=(2cy,\ x/2),\qquad M_c^2=c1,\qquad
 M_c^{-1}(x,y)=\Bigl(2y,\ \frac{x}{2c}\Bigr).
 \tag{\ref*{eq:M}$^d$}\label{eq:M-d}
\end{equation}

\emph{Taylor coefficients.}  With
$g_{c,d}(z)=\frac12f_{c,d}(M_c^{-1}z)$, the functional equation and
the recursion of Section~\ref{sec:uniqueness} become
\begin{gather}
 f_{c,d}(z/c)=\frac1c\Bigl(f_{c,d}(z)-f_{c,d}(M_c^{-1}z)^d\Bigr),
 \tag{\ref*{eq:f-functional-cd}$^d$}\label{eq:f-functional-cd-d}\\
 a_{j,k}(1-c^{1-n})=\bigl[(2g_{c,d})^d\bigr]_{j,k},
 \qquad j+k=n\geq2.
 \tag{\ref*{eq:scalar-recursion}$^d$}\label{eq:scalar-recursion-d}
\end{gather}
Indeed a monomial of degree $n$ contributes $c^{-n}a_{j,k}x^jy^k$ to
$f_{c,d}(z/c)$, and multiplying \eqref{eq:f-functional-cd-d} by $c$
and comparing coefficients gives \eqref{eq:scalar-recursion-d}.  As
$|c|<1$, the factor $1-c^{1-n}$ vanishes for no $n\geq2$; in degree
$1$ the equation is an identity, since $(2g_{c,d})^d$ has no terms of
degree less than $d$; and the right-hand side in degree $n$ involves
only homogeneous parts of degree at most $n-d+1$.  So there is exactly
one power series $f_{c,d}$ with $f_{c,d}(0,0)=0$ and
$Df_{c,d}(0,0)=(1,0)$ satisfying \eqref{eq:f-functional-cd-d}, and
its coefficients are rational functions of $c$, rational when $c$ is.
Its first terms, corresponding to those of \eqref{eq:taylor-start},
are
\begin{equation}
 f_{c,d}(x,y)=x+a_1y^d+a_2x^dy^{d-1}
   +a_3x^{d-1}y^{2d-1}+a_4x^{2d}y^{d-2}
   +O(|(x,y)|^{4d-3}),
 \tag{\ref*{eq:taylor-start}$^d$}\label{eq:taylor-start-d}
\end{equation}
where
\begin{align*}
 a_1&=\frac{2^d}{1-c^{1-d}},&
 a_2&=\frac{d\,2^{d-1}a_1}{(2c)^d(1-c^{2-2d})},\\
 a_3&=\frac{d\,2^{2d-1}a_2}{(2c)^{d-1}(1-c^{3-3d})},&
 a_4&=\frac{\tbinom d2\,2^{d-2}a_1^2}{(2c)^{2d}(1-c^{3-3d})}.
\end{align*}
For $c=\frac14$ and $d=2$ these are the coefficients
$-\frac43$, $\frac{64}{45}$, $-\frac{2048}{2835}$ and
$-\frac{256}{567}$ of \eqref{eq:taylor-start}.

\emph{The basin.}  The basin, its square map and its linearization are
\begin{align}
 \bB_{c,d}&=\{p\in\C^2:P_{c,d}^n(p)\to0\},
 \tag{\ref*{eq:basin}$^d$}\label{eq:basin-d}\\
 Q_{c,d}(x,y)&=\bigl(cx+(x^d+2cy)^d,\ cy+x^d/2\bigr),
 \tag{\ref*{eq:Q}$^d$}\label{eq:Q-d}\\
 K_{c,d}(p)&=\lim_{n\to\infty}c^{-n}Q_{c,d}^n(p)
 \qquad(p\in\bB_{c,d}).
 \tag{\ref*{eq:K-Q}$^d$}\label{eq:K-Q-d}
\end{align}
The proof of Proposition~\ref{prop:global-linearization} applies with
$\frac14$ replaced by $c$: now $|Q_{c,d}(p)-cp|\leq\kappa_0|p|^2$ for
$|p|\leq1$, $\kappa=|c|+\kappa_0r$ with $\kappa^2<|c|$, consecutive
terms of \eqref{eq:K-Q-d} differ by
$c^{-n-1}\bigl(Q_{c,d}(Q_{c,d}^np)-cQ_{c,d}^np\bigr)
=O(|c|^{-n}\kappa^{2n})$, and $\det DQ_{c,d}\equiv c^2$.  So
$K_{c,d}$ is a biholomorphism of $\bB_{c,d}$ onto $\C^2$ with
$K_{c,d}(p)=p+O(|p|^2)$ and $\det DK_{c,d}\equiv1$, and with
$H_{c,d}=K_{c,d}^{-1}$,
\begin{align*}
 K_{c,d}\circ Q_{c,d}&=cK_{c,d},&
 H_{c,d}(cz)&=Q_{c,d}(H_{c,d}(z)),\\
 K_{c,d}\circ P_{c,d}&=M_c\circ K_{c,d},&
 P_{c,d}\circ H_{c,d}&=H_{c,d}\circ M_c.
\end{align*}
The two coordinates of the last equation read
\begin{equation*}
 f(z)^d+2c\,g(z)=f(M_cz),\qquad \frac{f(z)}2=g(M_cz),
\end{equation*}
where $(f,g)=H_{c,d}$.  The second gives
$g(z)=\frac12f(M_c^{-1}z)$, and substituting it into the first, at
$M_c^{-1}z$, gives \eqref{eq:f-functional-cd-d} for $f$.  By
uniqueness $f=f_{c,d}$, so $f_{c,d}$ is entire and
$H_{c,d}=(f_{c,d},g_{c,d})$.
By \eqref{eq:f-functional-cd-d}, $f_{c,d}(z/c)=f_{c,d}(z)/c$ exactly
when $g_{c,d}(z)=0$, and $f_{c,d}$ maps the curve
$\bV_{c,d}=\{g_{c,d}=0\}=H_{c,d}^{-1}(\C\times\{0\})$ injectively
onto
\begin{align}
 \bS_{c,d}&=\{f_{c,d}(z):z\in\C^2,\ f_{c,d}(z/c)=f_{c,d}(z)/c\}
 \tag{\ref*{eq:S-intro}$^d$}\label{eq:S-intro-d}\\
 &=\{f_{c,d}(z):f_{c,d}(M_c^{-1}z)=0\}
 =\{f_{c,d}(M_c(u,v)):f_{c,d}(u,v)=0\}.
 \tag{\ref*{eq:S-def}$^d$}\label{eq:S-def-d}
\end{align}

\emph{Symmetry.}  Let $\omega_d=e^{2\pi i/(d^2-1)}$ and
$\sigma_d(x,y)=(\omega_dx,\omega_d^dy)$, so that $\sigma_2=\sigma$.
Then $P_{c,d}\circ\sigma_d=\sigma_d^d\circ P_{c,d}$, and as
$\sigma_d^{d^2}=\sigma_d$, $Q_{c,d}$ commutes with $\sigma_d$.  As in
the proof of Proposition~\ref{prop:symmetry},
\begin{equation}
 f_{c,d}\circ\sigma_d=\omega_df_{c,d},\qquad
 H_{c,d}\circ\sigma_d=\sigma_d\circ H_{c,d},
 \tag{\ref*{eq:symmetry}$^d$}\label{eq:symmetry-d}
\end{equation}
and every monomial $x^jy^k$ occurring in $f_{c,d}$ has
$j+dk\equiv1\pmod{d^2-1}$, as the four terms of
\eqref{eq:taylor-start-d} do.

\section{Properties of \texorpdfstring{$\bS$}{S}}
\label{sec:estimates}

Section~\ref{sec:bounds-proof} proves Theorem~\ref{thm:bounds},
together with its generalization Theorem~\ref{thm:bounds-d} to the
maps $P_{c,d}$, and Section~\ref{sec:computations} explains how the
figures are computed.  Sections~\ref{sec:real-segment}
and~\ref{sec:topology} prove properties of the real segment and the
components of $\bS$.

\subsection{Proof of Theorem~\ref{thm:bounds}}
\label{sec:bounds-proof}

Define the horizontal slice of the basin
\begin{equation}
 \bS'=\{x\in\C:(x,0)\in\bB\}.
 \label{eq:S-slice}
\end{equation}

\begin{proposition}[$\bS$ is a slice of the basin]
\label{prop:slice}
We have $\bS'=\bS$, and $f$ restricts to a biholomorphism
$\bV_g\to\bS$ with inverse $w\mapsto K(w,0)$.  In particular
$\bS$ is open.
\end{proposition}

\begin{proof}
Since $H$ maps $\C^2$ biholomorphically onto $\bB$, it
maps $\bV_g=H^{-1}(\C\times\{0\})$ biholomorphically onto
$\bB\cap(\C\times\{0\})=\bS'\times\{0\}$.  As $g=0$ on
$\bV_g$, this map is $z\mapsto(f(z),0)$, so $f$ maps
$\bV_g$ biholomorphically onto $\bS'$, with inverse
$w\mapsto K(w,0)$.  Hence $\bS'=f(\bV_g)=\bS$, and
$\bS$ is open because $\bB$ is.
\end{proof}

We need two estimates on the basin.  The first gives points of
the basin, and the second gives points outside it.

\begin{lemma}[Horizontal attraction]
\label{lem:horizontal-attraction}
Let $p\in\C^2$, write $P^n(p)=(x_n,y_n)$, and let
$0<r<\frac34$.  If $|x_{m-1}|,|x_m|<r$ for some $m\geq1$,
then $p\in\bB$.
\end{lemma}

\begin{proof}
For $n\geq1$ we have $y_n=x_{n-1}/2$, and hence
\begin{equation}
 x_{n+1}=\frac14x_{n-1}+x_n^2.
 \label{eq:x-recurrence}
\end{equation}
Put $\kappa=\frac14+r<1$.  If $|x_{n-1}|,|x_n|<r$ for some
$n\geq1$, then
\begin{equation*}
 |x_{n+1}|\leq\frac14|x_{n-1}|+|x_n|^2<r\kappa<r.
\end{equation*}
Starting from $n=m$, it follows that $|x_n|<r$ for all $n\geq m-1$.
Put $s_n=\max\{|x_n|,|x_{n-1}|\}$ for $n\geq m$.
Since $|x_n|^2\leq r|x_n|$, equation \eqref{eq:x-recurrence}
gives $|x_{n+1}|\leq\kappa s_n$, and applying the same estimate
once more gives $s_{n+2}\leq\kappa s_n$.  Therefore $x_n\to0$,
and $y_n=x_{n-1}/2\to0$.
\end{proof}

\begin{lemma}[A forward-invariant escape region]
\label{lem:escape-region}
Let $r>\frac54$, and
\begin{equation}
 \bR_r=\left\{(x,y)\in\C^2:|x|\geq r,\ |y|\leq\frac{|x|}{2}\right\}.
 \label{eq:escape-region}
\end{equation}
Then $P(\bR_r)\subseteq\bR_r$, and every orbit of $P$
beginning in $\bR_r$ tends to infinity.  In particular
$\bR_r\cap\bB=\emptyset$.
\end{lemma}

\begin{proof}
If $(x,y)\in\bR_r$ and $P(x,y)=(x',y')$, then
\begin{equation*}
 |x'|=|x^2+y/2|\geq|x|^2-\frac14|x|
 =|x|\left(|x|-\frac14\right)\geq\kappa|x|,
 \qquad\kappa=r-\frac14>1,
\end{equation*}
so $|x'|\geq|x|\geq r$ and
$|y'|=\frac12|x|\leq\frac12|x'|$.
Thus $P(x,y)\in\bR_r$, and along the orbit
$|x_n|\geq\kappa^n|x_0|$ tends to infinity.
\end{proof}

\begin{proof}[\normalfont\bfseries Proof of Theorem~\ref{thm:bounds}]
By Proposition~\ref{prop:slice},
$\bS=\{x:(x,0)\in\bB\}$ is open.  If $|x|<\frac34$,
choose $r$ with $|x|<r<\frac34$; the orbit of $(x,0)$ under
$P$ has $x_0=x$ and $x_1=x^2$, both of modulus less than $r$
since $|x|<1$, so $(x,0)\in\bB$ by Lemma~\ref{lem:horizontal-attraction}
with $m=1$.  If $|x|>\frac54$, then $(x,0)$ lies in the escape
region $\bR_{|x|}$ of Lemma~\ref{lem:escape-region}, so
$(x,0)\notin\bB$.  Hence $\bS$ contains $\bD(0,\frac34)$ and
lies in the closed disc of radius $\frac54$, and since $\bS$ is
open it lies in the open disc.
\end{proof}

\begin{gthm}[Bounds on $\bS_{c,d}$]
\label{thm:bounds-d}
For the maps
\begin{equation*}
 P_{c,d}(x,y)=\bigl(x^d+2cy,\ x/2\bigr),\qquad d\geq2,\quad 0<|c|<1,
\end{equation*}
with the objects built from them as in Section~\ref{sec:Pcd}, the set
$\bS_{c,d}$ is open and
\begin{equation*}
 \bD\bigl(0,(1-|c|)^{1/(d-1)}\bigr)\subseteq\bS_{c,d}
 \subseteq\bD\bigl(0,(1+|c|)^{1/(d-1)}\bigr).
\end{equation*}
\end{gthm}

\begin{proof}[\normalfont\bfseries Proof of Theorem~\ref{thm:bounds-d}]
Put $r_\pm=(1\pm|c|)^{1/(d-1)}$.  With Section~\ref{sec:Pcd} in
place of Sections~\ref{sec:uniqueness} and~\ref{sec:existence}, the
proofs of Proposition~\ref{prop:slice},
Lemmas~\ref{lem:horizontal-attraction} and~\ref{lem:escape-region},
and Theorem~\ref{thm:bounds} apply to the counterparts
\begin{gather}
 \bS'_{c,d}=\{x\in\C:(x,0)\in\bB_{c,d}\}=\bS_{c,d},
 \tag{\ref*{eq:S-slice}$^d$}\label{eq:S-slice-d}\\
 x_{n+1}=c\,x_{n-1}+x_n^d,
 \tag{\ref*{eq:x-recurrence}$^d$}\label{eq:x-recurrence-d}\\
 \bR_r=\Bigl\{(x,y)\in\C^2:|x|\geq r,\ |y|\leq\frac{|x|}2\Bigr\},
 \qquad r>r_+,
 \tag{\ref*{eq:escape-region}$^d$}\label{eq:escape-region-d}
\end{gather}
with the following changes.  In Lemma~\ref{lem:horizontal-attraction},
let $0<r<r_-$ and $\kappa=|c|+r^{d-1}<1$, and use
$|x_n|^d\leq r^{d-1}|x_n|$, so that
$|x_{n+1}|\leq|c||x_{n-1}|+|x_n|^d<r\kappa$ and
$s_{n+2}\leq\kappa s_n$.  In Lemma~\ref{lem:escape-region},
\begin{equation*}
 |x'|=|x^d+2cy|\geq|x|^d-|c||x|=|x|\bigl(|x|^{d-1}-|c|\bigr)
 \geq\kappa|x|,\qquad\kappa=r^{d-1}-|c|>1.
\end{equation*}
In the proof of Theorem~\ref{thm:bounds}, $x_1=x^d$, which has
modulus less than $r$ when $|x|<r<r_-<1$.
\end{proof}

Fatou's similar result \cite[pp.~1031--1032]{Fatou} considered the map
$x_1=y, y_1=2x+4xy-3y^2$ (like our $P^{-1}$), leading to two entire functions
(like our $f$ and $g$)
which can not both approach $-1$ at the same time, but which have
independent linear terms (and so take any pair of values near $(0,0)$).
Rosay and Rudin's invariant set for their Example~9.4
\cite{RosayRudin} is, in our coordinates, $\{(x,y):|x|>2+|y|\}$, and
gives $\bS\subseteq \bD(0,2)$.

The slices of $\bB$ along the two axes are $\bS$ and $2\bS$: since $T$
fixes the axis $x=0$,
$P(0,y)=M(0,y)=(y/2,0)$, so $(0,y)\in\bB$ if and only if
$(y/2,0)\in\bB$.  In particular $P(0,2w)=(w,0)$, and $K\circ P=M\circ K$
gives $K(0,2w)=M^{-1}K(w,0)$.  That these and all other slices of $\bB$ by
complex lines are bounded is shown in \cite[Example~9.4]{RosayRudin}.

\subsection{Computations}
\label{sec:computations}

Code reproducing all figures and numerical statements in this paper is
available at \url{https://github.com/mattfrank04/picturing-fb-reals} and
archived at \href{https://doi.org/10.5281/zenodo.24444648}{doi:10.5281/zenodo.24444648}.
We compute in two directions: backward through $H$, and forward
through $K$.

\emph{Backward.}  The recursion \eqref{eq:scalar-recursion} gives the
Taylor coefficients of $f$ exactly as rationals, though the series is
only useful near the origin; we use its degree-$40$ truncation on a
small polydisc about $0$.  To evaluate $H$ at $z$, we apply $M$ until
$M^nz$ lies in that polydisc, sum the series there, and apply $P^{-1}$
$n$ times, using $H\circ M^{-1}=P^{-1}\circ H$.  In double precision
this gives about twelve digits for $|z|\lesssim10$, and it produced the
contours in Figure~\ref{fig:contour}.  The shear product
\eqref{eq:backward-limit} converges like $4^{-n}$, but $Q^{-1}$
amplifies rounding errors, so it needs several hundred digits.  We
used it for spot checks, for instance of \eqref{eq:f-functional},
\eqref{eq:series}, and $\det DH\equiv1$.

\emph{Forward.}  Solving $f(x,y)=0$ for $y$ at large $x$ fails in
practice.  There the region $f>0$ lies within about $1.3\cdot10^{-4}x$
of the line $y=x$, so locating it requires evaluating $f$ to extreme
relative precision through the backward iteration, and sampling the
zero set from random starting points gives only a partial and unevenly
covered picture of $\bS$.  So for $\bS$ we use the forward route
\eqref{eq:K-limit}: iterating $P$ toward its attracting fixed point is
numerically stable, and $M^{-1}(x,y)=(2y,2x)$ is exact.  By
Proposition~\ref{prop:slice}, for $w\in \bS$ the point $K(w,0)$ is the
point of $\bV_g$ over $w$, and $K(0,2w)=M^{-1}K(w,0)$ is the zero of $f$
over $w$, so this route computes the zero curve of $f$ directly,
parametrized by $\bS$, with no root-finding in $f$.  We used it for
Figure~\ref{fig:S}, by escape testing on a grid, and for the dashed
curve in Figure~\ref{fig:contour}.  We also used it for the real edges
in Figure~\ref{fig:contour}: the real zeros of $f$ are the points
$K(0,2w)$ with $w$ real in $\bS$, that is, $w\in(-0.9903,0.8566)$, and
we reached each $x=4^\theta$, $1\leq\theta\leq8$ by bisection on $w$ at $60$
digits.  Escape testing also gave the boundary of $\bOmega$ in
Figure~\ref{fig:growth}.

\subsection{The real segment of \texorpdfstring{$\bS$}{S}}
\label{sec:real-segment}

The real fixed points of $P$ are $0$ and $q=(\frac34,\frac38)$, where
$x=x^2+x/4$.  The derivative
\[
 DP(q)=\begin{pmatrix}3/2&1/2\\1/2&0\end{pmatrix}
\]
has the eigenvalues $\lambda_u=(3+\sqrt{13})/4\approx1.651$ and
$\lambda_s=(3-\sqrt{13})/4\approx-0.151$, so $q$ is a saddle point.  The
rectangle $[0,\frac34)\times[0,\frac38)$ lies in $\bB$: for $(x,y)$ in
it, $x$ and $x^2+y/2$ lie in $[0,\frac34)$, so
Lemma~\ref{lem:horizontal-attraction} applies with $m=1$.  As $q$ is in
its closure but, being fixed, not in $\bB$, $q$ lies on the boundary
of $\bOmega$; it is the only explicitly known point there.

\begin{proposition}[The real segment of $\bS$]
\label{prop:real-segment}
$\bS\cap\R$ is an interval $(w_-,w_+)$.
\end{proposition}

\begin{proof}
Write $x_n(w)$ for the first coordinate of $P^n(w,0)$, so that
$x_0=w$, $x_1=w^2$, and, by \eqref{eq:x-recurrence},
$x_{n+1}=x_n^2+\frac14x_{n-1}$ and
$x_{n+1}'=2x_nx_n'+\frac14x_{n-1}'$.  For $w>0$, induction gives
$x_n>0$ and $x_n'>0$ for all $n$.  For $w\leq-\frac34$, the terms
$x_1=w^2$ and $x_2=w^4+\frac w4=w(w^3+\frac14)$ are positive with
$x_1'=2w<0$ and $x_2'=4w^3+\frac14<0$, so $x_n>0$ and $x_n'<0$ for all
$n\geq1$.  Hence if $0\leq w<w'$ and $w'\in \bS$, then
$0\leq x_n(w)\leq x_n(w')\to0$ and $w\in \bS$; similarly if
$w'<w\leq-\frac34$.  With $\bD(0,\frac34)\subseteq \bS$ and $\bS$ bounded
and open (Theorem~\ref{thm:bounds}), $\bS\cap\R=(w_-,w_+)$.
\end{proof}

Numerically, $w_-\approx-0.9903$ and $w_+\approx0.8566$.  As
$P(0,2w)=(w,0)$, the vertical segment $\{0\}\times2(\bS\cap\R)$ is the
image under $H$ of the real zeros of $f$.  So the real zeros of $f$
form one real-analytic curve, $\{K(0,2w):w_-<w<w_+\}$, whose two ends
are the red and blue edges of Figure~\ref{fig:contour}.  In
\cite{FrankII} we show that the real points with bounded backward
orbits under $P$ are $0$, $q$, and the two branches of the real
unstable manifold of $q$, and that the ends of the real zero curve
follow the image under $K$ of one of these branches.

\subsection{Topology of \texorpdfstring{$\bS$}{S}}
\label{sec:topology}

\begin{proposition}[Components of $\bS$]
\label{prop:simply}
Each connected component of $\bS$ is simply connected, and hence
biholomorphic to the unit disc.
\end{proposition}

\begin{proof}
Let $\bS_0$ be a component of $\bS$, let $\bJ\subseteq\bS_0$ be a
Jordan curve, and let $\bI$ be the bounded component of
$\C\setminus\bJ$.

In the maximum norm, $|P(x,y)|\leq\frac34|(x,y)|$ on the closed
bidisc $\overline{\bD(0,\frac14)}^2$, since
$|x^2+\frac y2|\leq(\frac14+\frac12)|(x,y)|$ and
$|\frac x2|\leq\frac12|(x,y)|$; so $P$ maps the closed bidisc into
$\bD(0,\frac14)^2\subseteq\bB$.  Since $P^n\to0$ uniformly on compact
subsets of $\bB$, $P^n(\bJ\times\{0\})\subseteq\bD(0,\frac14)^2$ for
large $n$, and by the maximum principle for the coordinates of
$x\mapsto P^n(x,0)$, also
$P^n(\bI\times\{0\})\subseteq\bD(0,\frac14)^2\subseteq\bB$.  Thus
$\bI\subseteq\bS$, and since $\bI\cup\bJ$ is connected and meets
$\bS_0$, $\bI\subseteq\bS_0$.  Hence $\bS_0$ is simply connected.  It
is bounded by Theorem~\ref{thm:bounds}, so the Riemann mapping theorem
applies.
\end{proof}

Proposition~\ref{prop:simply} implies that every
component of $\bS$ is a disc, and the figures suggest only one such disc,
composed of line segments from the origin.  Since $\bS$ meets each of
the lines $\R$, $\omega\R$ and $\omega^2\R$ in an interval containing
$0$ (Proposition~\ref{prop:real-segment} and \eqref{eq:S-symmetry}),
every component of $\bS$ not containing $0$ lies in one of the six
open sectors of angle $\pi/3$ between these lines, and by the
symmetries \eqref{eq:S-symmetry} such components would come in sets of
six.

\begin{conjecture}
\label{conj:connected}
$\bS$ is star-shaped about $0$, hence connected and biholomorphic to
a disc.
\end{conjecture}

Numerically, rays from $0$ leave $\bS$ only once.  Even connectedness is
not automatic: in one variable, the basin of an attracting fixed
point of a polynomial typically has infinitely many components, and a
slice of a connected domain in $\C^2$ may well be disconnected.

\section{Definability}
\label{sec:logic}

This section proves Theorem~\ref{thm:immediate-nonqm}, and discusses
what becomes definable when $\exp$ is added.

\subsection{Defining the real line}
\label{sec:defR}

\begin{figure}[t]
\centering
\includegraphics[width=\textwidth]{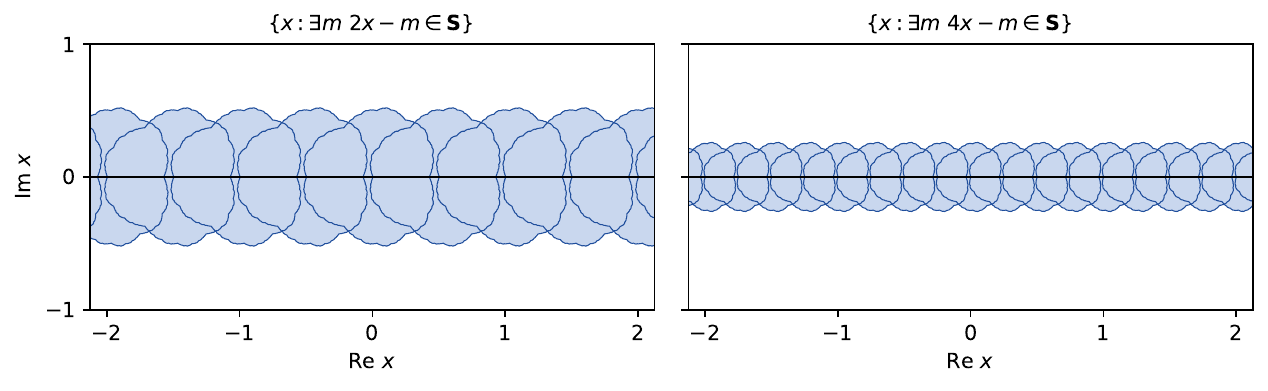}
\caption{The sets $\{x:\exists m\in\Z\ nx-m\in \bS\}$ for $n=2$ (left),
a union of copies of $\bS/2$ centred at the half-integers, and $n=4$
(right), a union of copies of $\bS/4$ centred at the quarter-integers.
By Theorem~\ref{thm:bounds} each lies in the
strip $|\operatorname{Im}x|<5/(4n)$,
and their intersection over all $n$ is $\R$.}
\label{fig:R}
\end{figure}

We prove Theorem~\ref{thm:immediate-nonqm}, with the parameter-free
definition \eqref{eq:R-intro} of the real line in
$(\C;+,\cdot,f,\Z)$.
Figure~\ref{fig:R} shows the sets defined by the right-hand side for
$n=2$ and $n=4$.

\begin{proof}[\normalfont\bfseries Proof of Theorem~\ref{thm:immediate-nonqm}]
The set $\bS$ is definable without parameters in
$(\C;+,\cdot,f)$ by \eqref{eq:S-intro}.  By
Theorem~\ref{thm:bounds}, it contains a nonempty open disc and
its complement contains the open set $\{x:|x|>\frac54\}$.
Thus neither $\bS$ nor its complement is countable.

For the definition of $\R$, let $x\in\C$.  If $x\in\R$ and
$n\in\Z$, let $m$ be an integer nearest to $nx$.  Then
$|nx-m|\leq\frac12<\frac34$, so $nx-m\in\bS$ by
Theorem~\ref{thm:bounds}.
Conversely, if $\operatorname{Im}x\neq0$, choose $n\in\Z$ with
$|n\operatorname{Im}x|\geq\frac54$.  Then for every $m\in\Z$,
\begin{equation}
 |nx-m|\geq|\operatorname{Im}(nx-m)|
 =|n\operatorname{Im}x|\geq\frac54,
 \label{eq:R-distance}
\end{equation}
so $nx-m\notin\bS$ by Theorem~\ref{thm:bounds}.
\end{proof}

\begin{gthm}[Defining the real line with $f_{c,d}$]
\label{thm:R-d}
For the maps $P_{c,d}$ of \eqref{eq:P-d}, with $d\geq2$ and
$0<|c|<1$ and the objects built from them as in
Section~\ref{sec:Pcd}, let $k$ be a positive integer with
$k(1-|c|)^{1/(d-1)}>\frac12$.  Then $(\C;+,\cdot,f_{c,d})$ is not
quasiminimal, and $(\C;+,\cdot,f_{c,d},\Z)$ defines the real line,
with the parameter $c$, by
\begin{equation*}
 x\in\R\quad\Longleftrightarrow\quad
 (\forall n\in\Z)(\exists m\in\Z)\ (nx-m)/k\in\bS_{c,d}.
\end{equation*}
If $c$ is rational, no parameter is needed.
\end{gthm}

\begin{proof}[\normalfont\bfseries Proof of Theorem~\ref{thm:R-d}]
The set $\bS_{c,d}$ is definable with the parameter $c$ by
\eqref{eq:S-intro-d}, and without parameters when $c$ is rational.
Put $r_\pm=(1\pm|c|)^{1/(d-1)}$.  The proof of
Theorem~\ref{thm:immediate-nonqm} applies, with
Theorem~\ref{thm:bounds-d} in place of Theorem~\ref{thm:bounds}: for
real $x$, an integer $m$ nearest to $nx$ gives
$|(nx-m)/k|\leq1/(2k)<r_-$; for nonreal $x$, choose $n$ with
$|n\operatorname{Im}x|\geq kr_+$, and then \eqref{eq:R-distance}
becomes
\begin{equation}
 \left|\frac{nx-m}{k}\right|
 \geq\left|\operatorname{Im}\frac{nx-m}{k}\right|
 =\frac{|n\operatorname{Im}x|}{k}\geq r_+.
 \tag{\ref*{eq:R-distance}$^d$}\label{eq:R-distance-d}
\end{equation}
\end{proof}

\begin{remark}
\label{rem:anyFB}
The proof uses only that $\bS$ is definable, bounded, and
contains a disc about $0$, and a bounded definable set with nonempty
interior can be translated and scaled to contain one.  So any
Fatou--Bieberbach biholomorphism whose domain meets some complex line
in a bounded nonempty set would serve; what is specific here is that
$f$ and $\bS$ are explicit enough to be computed and drawn.
\end{remark}

The integers are eliminable in the presence of exponentiation:

\begin{corollary}
\label{cor:zilber}
If $f$ is definable in the complex exponential field, then that field
is not quasiminimal, and the real line is definable in it.
\end{corollary}

\begin{proof}
The hypothesis makes the set $\bS$ definable in $(\C,+,\cdot,\exp)$;
by Theorem~\ref{thm:immediate-nonqm} it is neither countable
nor cocountable. Since $\Z$ is definable in the same structure by
$n\in\Z \Longleftrightarrow\forall t\,(\exp(t)=1\rightarrow \exp(nt)=1)$,
the hypothesis also makes $\R$ definable from $\Z$ and $f$ by
\eqref{eq:R-intro}.
\end{proof}

\subsection{Exponential definability}
\label{sec:definability}

Boxall proved that in the complex exponential field every set of the
form
\begin{equation*}
 \{x:\exists\bar y\ \bt(x,\bar y)=0\},
\end{equation*}
with $\bt$ a term built from $+$, $\cdot$, $\exp$, and parameters, is
countable or cocountable \cite{Boxall}.  As Wilkie points out, this is
special to $\exp$: by Alexander's characterization of the projections
of zero sets of entire functions $a:\C^2\to\C$, there are entire $a$
for which $\{x:\exists y\ a(x,y)=0\}$ is neither countable nor
cocountable \cite{Alexander,Wilkie}.

By contrast, Dembner's set which is neither countable nor
cocountable, for a unary entire function $h$, contains a neighborhood
of $0$ and omits a Cantor set, so it does not immediately define $\R$
in $(\C,+,\cdot,h,\Z)$; it uses two equations:
\begin{equation*}
 \bX=\{x:\exists r\,\exists s\ (x=a_1(s)-b_1(r)\,\wedge\,
 a_2(s)=b_2(r))\},
\end{equation*}
with unary entire functions $a_1$, $a_2$, $b_1$, $b_2$ definable from a single function
\cite{Dembner}.

The set $\bS$ here also uses a conjunction of two equations:
\begin{equation*}
 \bS=\{w:\exists x\,\exists y\ (w=f(x,y)\,\wedge\,
 f(4x,4y)=4f(x,y))\}.
\end{equation*}
However, this definition is not based on unary functions, and in fact
the curve $\bV_g=\{z\in\C^2:f(4z)=4f(z)\}=H^{-1}(\C\times\{0\})$
contains no
nonconstant entire curve. Indeed, $f$ maps $\bV_g$ injectively onto the
bounded set $\bS$ (Proposition~\ref{prop:slice}). If $h_1$ and $h_2$
were entire with $(h_1(t),h_2(t))\in\bV_g$ for all $t$, then
$f(h_1,h_2)$ would be a bounded entire function, hence constant, and
so $(h_1,h_2)$ would be constant. The same holds for the zero set $\bV_f=M^{-1}\bV_g$ of $f$.

This suggests asking what happens when only the zero set is named:
\begin{question}
\label{q:V}
With $\bV_f=\{(u,v)\in\C^2:f(u,v)=0\}$, does $(\C;+,\cdot,\exp,\bV_f)$
define the reals?
\end{question}

The proofs here do not answer this question: $\bS$ is the image of $\bV_f$
under $(u,v)\mapsto f(v/2,u/2)$, a bounded holomorphic function on $\bV_f$
that need not be definable from $\bV_f$. While the curve determines $f$,
this uses a definition which is not obviously first-order,
e.g. by an infinite product like $f(0,t)=(-4t^2/3)\prod_k(1-t/t_k)e^{t/t_k}$
over the nonzero zeros $t_k$ of $f(0,\cdot)$. The general definition is given
by Hadamard's theorem, which says here that because $f$ has order at most
$1$, on each complex line through the origin, $f$ is the canonical product
over its zeros on that line, normalized by Taylor terms of degrees $1$ and $2$.
Nor does the curve alone obviously bound anything: numerically, $v/u$
takes essentially all values on $\bV_f$.

The similarity of logical forms here and in Dembner's paper suggests focusing
on a particular case of the quasiminimality conjecture, which would
show that neither is
exponentially definable:
\begin{conjecture}[The quasiminimality conjecture for images of curves]
\label{q:exp}
Let $\bt_1$ and $\bt_2$ be terms in two variables $r,s$, built from $+$, $-$,
$\cdot$, complex constants, $\exp$, and the Mittag-Leffler functions
$E_{\alpha,\beta}(t)=\sum_{k\geq0}t^k/\Gamma(\alpha k+\beta)$ with
$\alpha,\beta=1,2,3,\ldots$.
Then $$\{x\in\C:\exists r\,\exists s\ (x=\bt_1(r,s)\wedge \bt_2(r,s)=0)\}$$
is countable or cocountable.
\end{conjecture}

Here, the inclusion of these Mittag-Leffler functions is a natural subcase
of the quasiminimality conjecture, because each $E_{\alpha,\beta}$
is definable in the complex exponential field using
$E_{\alpha,\beta}(0)=1/(\beta-1)!$ and
\[
 s^{\beta-1}E_{\alpha,\beta}(s^\alpha)=\frac1\alpha\sum_{k=0}^{\alpha-1}
 \omega_\alpha^{-k(\beta-1)}\exp(\omega_\alpha^ks)
 -\sum_{\substack{0\leq j<\beta-1\\ \alpha|\beta-1-j}}
\frac{s^j}{j!},\qquad\omega_\alpha=e^{2\pi i/\alpha}.
\]
This allows terms using not only $E_{1,1}(t)=\exp(t)$ but also functions
such as $E_{1,2}(t)=(e^t-1)/t$, $E_{2,1}(t)=\cosh(\sqrt t)$,  and
$E_{2,2}(t)=\sinh(\sqrt t)/\sqrt{t}$ which might model some features of
Dembner's unary functions or the above $f$.

The special case of this conjecture where $\bt_1$ depends only on $r$ or only
on $s$, and uses no Mittag-Leffler functions, reduces to Boxall's theorem.
The special case of this conjecture where $\bt_2$ depends only
on $r$ or only on $s$ is trivial, because it reduces to the images
under unary functions of countable or cocountable sets. In particular,
if $\bt_2$ is identically $0$, then the set is the image of $\C^2$ under an
entire function, which is a point or omits at most one value.

A counterexample to Conjecture~\ref{q:exp} would most directly be a
pair of terms for which $\{\bt_1(r,s):\bt_2(r,s)=0\}$ is bounded with nonempty
interior as $\bS$ is, and would disprove Zilber's quasiminimality
conjecture.  It need not approximate $f$: the image of an exponentially
definable curve under an exponentially definable function could be
bounded with nonempty interior even if neither satisfies the identities
that characterize $f$.  Dembner's example and the one here show that
general entire functions can produce sets of this form that are neither
countable nor cocountable, so a proof must use something special to
$\exp$ and the functions $E_{\alpha,\beta}$.  Whether curves cut out by
exponentially definable functions can behave similarly is the
dynamical and logical content of the quasiminimality conjecture for
examples like this.

\section{Growth and exponential quotients}
\label{sec:regular}

This section proves Theorem~\ref{thm:notterm} and its generalization
Theorem~\ref{thm:notterm-d}.  Section~\ref{sec:growth} proves that
$t\mapsto f(t,0)$ does not have completely regular growth,
Section~\ref{sec:quot} shows that quotients of exponential polynomials
do, Section~\ref{sec:notterm} deduces that $t\mapsto f(t,0)$ is not an
exponential quotient, Section~\ref{sec:Cd} extends both to the maps $P_{c,d}$, and
Section~\ref{sec:ML} discusses the Mittag-Leffler functions.

\subsection{Growth of \texorpdfstring{$t\mapsto f(t,0)$}{f(t,0)}}
\label{sec:growth}

Let $\Gm(p)=\lim_n4^{-n}\log^+|Q^{-n}(p)|$, in the maximum norm,
be the backward escape rate of $Q$, so that
$\Gm(Q^{-1}p)=4\Gm(p)$.  It is the backward Green function of the
H\'enon map $P$.  It is continuous on $\C^2$, zero exactly on the set
$\bK^-$ of points with bounded backward orbits, and pluriharmonic off
$\bK^-$; the set $\bK^-$ meets the set $\bK^+$ of points with bounded
forward orbits in a compact set; and $\Gm(p)\leq\log^+|p|+\kappa_0$
\cite{BedfordSmillieI}.
Put $A(t)=\Gm(H(t,0))$ for $t\in\C$.  This is a continuous
subharmonic function, harmonic where it is positive.  As
$H(4z)=Q^{-1}(H(z))$,
$A(t)=\lim_n4^{-n}\log^+|H(4^nt,0)|$ and $A(4t)=4A(t)$.
Write $f_0(t)=f(t,0)$.

An entire function $h$ has order
$\rho=\limsup_{r\to\infty}\log\log M_h(r)/\log r$, where
$M_h(r)=\max(1,\max_{|t|\leq r}|h(t)|)$; when $0<\rho<\infty$, its
type is $\limsup_{r\to\infty}\log M_h(r)/r^\rho$, and it has finite
type if this is finite.

\begin{proposition}[Order]
\label{prop:order-main}
The function $t\mapsto f(t,0)$ has order exactly $1$ and finite
positive type, and $A$ is not identically $0$.
\end{proposition}

\begin{proof}
The inverse $P^{-1}$ has degree $2$, so $Q^{-1}$ has degree $4$.
The argument of Corollary~\ref{cor:order} gives
$M_H(4r)\leq\kappa_1M_H(r)^4$ and hence $\log M_H(r)=O(r)$, so $f_0$ has order at most $1$, and finite type
if its order is $1$.

If $A$ were identically $0$, then $H(t,0)$ would lie in
$\bK^-$ for every $t$; as also $H(t,0)\in\bB\subseteq\bK^+$,
the map $t\mapsto H(t,0)$ would be bounded and entire, hence
constant, contradicting $DH(0)=1$.  If $A(t_0)>0$, then
\begin{equation*}
 \log^+|H(4^nt_0,0)|\geq
 \Gm(H(4^nt_0,0))-\kappa_0
 =4^nA(t_0)-\kappa_0,
\end{equation*}
so $t\mapsto H(t,0)$ has order at least $1$.  From the
functional equation and the definition of $g$ we have
\begin{equation}
 16g(t,0)^2=4f_0(t)-f_0(4t).
 \label{eq:g-identity}
\end{equation}
If $f_0$ had order less than $1$, the right-hand side would
have order less than $1$, and so would $g(t,0)$, as an entire
function and its square have the same order.  This contradicts
the order established for $H(t,0)$.

If $f_0$ had zero type, then $\log^+|f_0(t)|=o(|t|)$ uniformly as
$|t|\to\infty$.  By \eqref{eq:g-identity}, the same would hold for
$g(t,0)$, forcing $A\equiv0$.  Thus $f_0$ has positive type.
\end{proof}

By Proposition~\ref{prop:symmetry}, $H\circ\sigma=\sigma\circ H$,
and as $\sigma$ preserves the maximum norm,
$A(\omega t)=A(t)$.

For an entire function $h$ of order $\rho>0$ and finite type, its
indicator is
\begin{equation*}
 \iota_h(\varphi)=\limsup_{r\to\infty}
 \frac{\log|h(re^{i\varphi})|}{r^\rho};
\end{equation*}
it is finite and continuous \cite{Levin} (Levin writes $h_f$ for the
indicator of $f$).

\begin{lemma}
\label{lem:crg}
Let $\iota$ be the indicator of $f_0$.  Then
\begin{equation*}
 0\leq A(re^{i\varphi})\leq2\iota(\varphi)^+r
\end{equation*}
for all $r\geq0$ and all $\varphi$.
\end{lemma}

\begin{proof}
Write $h(t)=f_0(t)$ and $\tilde h(t)=g(t,0)$, so that
$(2\tilde h(t))^2=h(t)-\frac14h(4t)$ by \eqref{eq:g-identity}.  Fix
$\varphi$, and put $\kappa=\iota(\varphi)$.  For every
$\varepsilon>0$, the definition of the indicator gives
\begin{equation*}
 \log^+|h(re^{i\varphi})|\leq(\kappa^++\varepsilon)r
\end{equation*}
for all sufficiently large $r$.  The identity, applied at $r$ and $4r$,
then gives
\begin{equation*}
 \log^+|\tilde h(re^{i\varphi})|\leq2(\kappa^++\varepsilon)r+O(1).
\end{equation*}
Apply these estimates at $r=4^ns$, divide by $4^n$, and let
$n\to\infty$, then $\varepsilon\to0$.  By the definition of $A$ this
yields $A(se^{i\varphi})\leq2\kappa^+s$ for $s>0$; the assertion at
$s=0$ is immediate.
\end{proof}

Such a function $h$ has \emph{completely regular growth} (with
respect to $r^\rho$) if there is a set
$\bE\subseteq\C$, covered by discs $\bD(t_j,r_j)$ with
$\sum_{|t_j|<r}r_j=o(r)$, such that
$\log|h(re^{i\varphi})|/r^\rho\to\iota_h(\varphi)$ as $r\to\infty$
with $re^{i\varphi}\notin\bE$, uniformly in $\varphi$; in general
$r^\rho$ is replaced by a proximate order $r^{\rho(r)}$ \cite{Levin}.
Exponential polynomials $\sum_ka_ke^{b_k}$, with polynomials $a_k$
and $b_k$, have completely regular growth \cite[Lemma~1.3]{HITW15}, as
do the Mittag-Leffler functions $E_{\alpha,\beta}$ of
Section~\ref{sec:definability}, of order $1/\alpha$ \cite{Levin}.

\begin{theorem}[No completely regular growth]
\label{thm:crg}
The function $t\mapsto f(t,0)$ does not have completely regular
growth.
\end{theorem}

\begin{proof}
Suppose it does, and let $\iota$, $h$, $\tilde h$ be as in the proof of
Lemma~\ref{lem:crg}.  We first show that equality holds in
Lemma~\ref{lem:crg}.  Fix $\varphi$ and put $\kappa=\iota(\varphi)$.
If $\kappa\leq0$, the lemma already gives $A=0$ on the ray.  If
$\kappa>0$, the discs covering $\bE$ have $\sum_{|t_j|<R}r_j=o(R)$, so
$r_j=o(|t_j|)$, and the intersection of $\bE$ with the segment
$[0,R]e^{i\varphi}$ has length $o(R)$.  Hence the set of $s\in[1,4]$
for which $4^nse^{i\varphi}$ or $4^{n+1}se^{i\varphi}$ belongs to
$\bE$ has measure $o(1)$.  For the other $s$,
\begin{align*}
 \log|h(4^nse^{i\varphi})|&=\kappa4^ns+o(4^n),\\
 \log|h(4^{n+1}se^{i\varphi})|&=\kappa4^{n+1}s+o(4^n),
\end{align*}
uniformly in $s$.  The second term dominates in the identity, giving
$\log|\tilde h(4^nse^{i\varphi})|=2\kappa4^ns+o(4^n)$.  Consequently
$4^{-n}\log^+|H(4^nse^{i\varphi},0)|$ converges in measure to
$2\kappa s$.  It also converges pointwise to $A(se^{i\varphi})$.  Thus
$A(se^{i\varphi})=2\kappa s$ almost everywhere on $[1,4]$, then
everywhere on $[1,4]$ by continuity, and for all $s>0$ by
$A(4t)=4A(t)$.

So $A(re^{i\varphi})=r\nu(\varphi)$ with $\nu=2\iota^+$ continuous.  On
the open cone $\{A>0\}$, $A$ is harmonic, so $\nu''+\nu=0$ on each
component of $\{\nu>0\}$, and there
$\nu(\varphi)=\kappa\cos(\varphi-\varphi_0)$ with $\kappa>0$.  Such a
component is an arc at whose ends $\nu$ vanishes, so it has length
exactly $\pi$, and the set $\{A>0\}$ is a union of disjoint open
half-planes bounded by lines through $0$.  It is therefore either a
single open half-plane or the complement of a line through $0$.
Neither is invariant under multiplication by $\omega$, but $\{A>0\}$
is, since $A(\omega t)=A(t)$.  So $\{A>0\}$ is empty, contradicting
Proposition~\ref{prop:order-main}.
\end{proof}

Symmetry alone does not prevent completely regular growth:
$h(t)=e^t+\omega^2e^{\omega t}+\omega e^{\omega^2t}=3tE_{3,2}(t^3)$ has
order $1$,
satisfies $h(\omega t)=\omega h(t)$, and has completely regular
growth, with indicator $\max_k\cos(\varphi-2\pi k/3)$.  The
proof uses in addition that $A$, unlike $\log|f_0(t)|$, is
harmonic wherever it is positive, which comes from the
pluriharmonicity of $\Gm$ off $\bK^-$.

\begin{figure}[t]
\centering
\includegraphics[width=\textwidth]{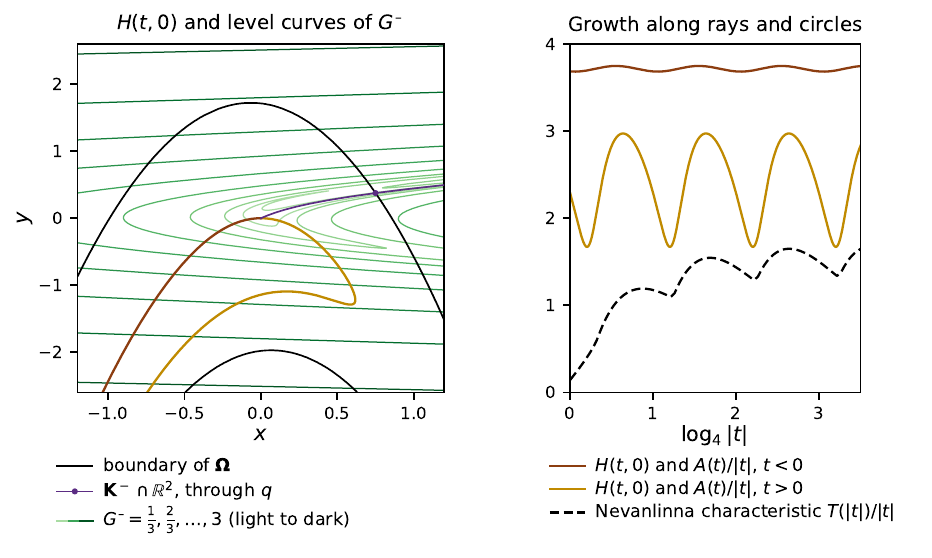}
\caption{Left: the real basin $\bOmega$, whose boundary passes through
the saddle point $q$; the paths $H(t,0)$ for $t>0$ (gold) and $t<0$
(brown), which $Q^{-1}$ maps into themselves, taking $H(t,0)$ to
$H(4t,0)$; level curves of the Green function $\Gm$, in green; and, in
purple, the real zero set $\bK^-\cap\R^2$ of $\Gm$
(Section~\ref{sec:real-segment}).  Right, against $\log_4|t|$:
$A(t)/|t|$ for $t<0$ (brown) and $t>0$ (gold), where
$A(t)=\Gm(H(t,0))$, periodic as $A(4t)=4A(t)$, and $T(|t|)/|t|$ for
the Nevanlinna characteristic $T$ of $t\mapsto f(t,0)$ (dashed).
Completely regular growth would
make the brown and gold curves constant and the dashed curve tend to a
constant.}
\label{fig:growth}
\end{figure}

The function $A$ is far from homogeneous (Figure~\ref{fig:growth}).
Numerically, $A(t)/t$ ranges from about $1.670$ to $2.973$ over a
period on the positive axis, and $A(-t)/t$ from about $3.683$ to
$3.748$.  In interval arithmetic, the script
\texttt{verify\_growth.py} in the repository certifies that
$A(t)/t<1.71$ for $1.37\leq t\leq1.38$ and $A(t)/t>2.96$ for
$2.49\leq t\leq2.51$.  It
uses that the region $|y|\geq\max(|x|,1)$ is invariant under $Q^{-1}$,
with $284|y|^4\leq|y'|\leq804|y|^4$ there.

The averages of $\log^+|f_0|$ over circles oscillate in the same way.
As $f_0$ is entire, its Nevanlinna characteristic is
\begin{equation*}
 T(r)=\frac1{2\pi}\int_0^{2\pi}\log^+|f_0(re^{i\varphi})|\,d\varphi,
\end{equation*}
and completely regular growth would make $T(r)/r$ converge to
$\frac1{2\pi}\int_0^{2\pi}\iota(\varphi)^+\,d\varphi$
\cite{Levin}.  Instead, numerically, for $r\geq6$ the differences
between $T(4r)$ and $4T(r)+3\log4$, and between $T(r)+\log4$ and half
the mean of $A$ over the circle $|t|=r$, are less than $10^{-4}$, and
less than $10^{-11}$ away from the dips of $T(r)/r$.  So $(T(r)+\log4)/r$
is very nearly periodic in $\log_4r$, ranging from about $1.355$ to
$1.685$ (Figure~\ref{fig:growth}).

The level curves of $\Gm$ also explain the shape of the contours of
$f$ in Figure~\ref{fig:contour}.  Where $H(z)$ lies in the region
$|y|\geq\max(|x|,1)$, $\Gm(H(z))=\log|g(z)|+O(1)$, with
$g(x,y)=\frac12f(2y,2x)$ and the $O(1)$ between $\frac13\log284$ and
$\frac13\log804$, so the large contours of $\Gm\circ H$ on $\R^2$ are
close to contours of $|f|$ after $(x,y)\mapsto(2y,2x)$; and
$\Gm\circ H$ vanishes on the real curve $K(\bK^-\cap\bOmega)$, around
which the contours of $f$ fold.

Theorem~\ref{thm:crg} is an analogue for $f$ of theorems about
Poincar\'e functions.  For a real polynomial $a$ of degree $m\geq2$
with $a(0)=0$ and $a'(0)=\lambda>1$, the Poincar\'e function $h$, with
$h(\lambda t)=a(h(t))$, $h(0)=0$, $h'(0)=1$, grows like
$\exp\bigl(t^\rho \eta(\log_\lambda t)\bigr)$ in suitable sectors, where
$\rho=\log_\lambda m$ and $\eta$ is periodic of period $1$; Derfel,
Grabner, and Vogl showed that $\eta$ is constant if and only if $a$ is
linearly conjugate to $t^m$ or to a Chebyshev polynomial \cite{DGV}.
These exceptional cases give $\exp$: the function $h(t)=\exp(t)-1$
satisfies $h(2t)=h(t)^2+2h(t)$, and $s\mapsto s^2+2s$ is conjugate to
$s\mapsto s^2$.  They give $\cosh\sqrt t$ similarly, from the
Chebyshev polynomial $2s^2-1$.  By \eqref{eq:poincare}, $H$ is the
Poincar\'e function of $Q^{-1}$, which is of neither kind.

\begin{remark}[Zeros of $t\mapsto f(t,0)$]
\label{rem:zeros}
Let $\mathbf Y=\{|y|\geq\max(|x|,1)\}$, which is invariant under
$Q^{-1}$.  If $H(t,0)\in\mathbf Y$ on the circle $|t|=r$, then so is
$H(4^kt,0)$, and as the coordinates $4f-16g^2$ and $4g-8(2f-8g^2)^2$
of $H(4t,0)=Q^{-1}H(t,0)$ are dominated on $\mathbf Y$ by $-16g^2$
and $-512g^4$, Rouch\'e's theorem shows that $f(t,0)$ does not vanish
on $|t|=4^{k+1}r$ and has there $2\cdot4^k$ times as many zeros inside
as $g(t,0)$ has inside $|t|=r$.
\end{remark}

Numerically, $H(t,0)\in\mathbf Y$ for $1.47\leq|t|\leq5.2$, where
$g(t,0)$ has $8$ zeros inside.  So $f(t,0)$ has exactly $4^{k+2}$
zeros in $|t|<r$ for $4^k\cdot5.87\leq r\leq4^{k+1}\cdot5.2$; besides
$0$ and $1.325\,\omega^j$, its zeros come in bursts of $3\cdot4^{k+1}$
in the thin annuli $4^k\cdot5.2<|t|<4^k\cdot5.87$, near the six rays
$\arg t=\pm0.058\pi+2\pi j/3$.  So they are not regularly distributed,
as Theorem~\ref{thm:crg} requires \cite[Ch.~III]{Levin}.  As $(u,v)=(t,0)$ is the zero of $f$ over
$w=f(0,t/2)\in\bS$, these are the zeros of $v$ on $\bS$; they lie just
outside the curves $|u|=4^{k+1}$ of Figure~\ref{fig:S}.

\subsection{Regular growth of quotients and powers}
\label{sec:quot}

By contrast with Theorem~\ref{thm:crg}, quotients of exponential
polynomials do have completely regular growth.

\begin{lemma}[Regular growth of quotients]
\label{lem:quot-crg}
Let $h$ be an entire function of order $\rho>0$ that is a quotient of
exponential polynomials whose exponents have degree at most $\rho$.
Then $\rho$ is an integer, and $h$ has completely regular growth.
\end{lemma}

\begin{proof}
Write $h=\Phi/\Psi$ for such exponential polynomials, with
$\Psi\not\equiv0$, and
put $m=\lfloor\rho\rfloor$, so that the exponents of $\Phi$ and $\Psi$
have degree at most $m$.  If $m=0$, then $h$ is a quotient of
polynomials, hence a polynomial, of order $0$; so $m\geq1$.  Whichever
of $\Phi$ and $\Psi$ has order $m$ has completely regular growth with
respect to $r^m$ \cite[Lemma~1.3]{HITW15}; whichever has smaller order
has logarithm of modulus $o(r^m)$ outside a set as in the
definition.
So outside such a set $\bE$,
\begin{equation*}
 \frac{\log|h(re^{i\varphi})|}{r^m}\to
 \nu(\varphi)=\iota_\Phi(\varphi)-\iota_\Psi(\varphi)
\end{equation*}
uniformly in $\varphi$, where $\iota_\Phi$ or $\iota_\Psi$ is $0$ if
$\Phi$ or $\Psi$ has order less than $m$.  The discs covering $\bE$ that meet $\{R\leq|t|\leq2R\}$
have total radius $o(R)$, so for large $R$ some circle $|t|=r$ with
$R\leq r\leq2R$ misses $\bE$, and on it
$\log|h|\leq(\max\nu+1)r^m$.  By the maximum principle,
$\log\max_{|t|\leq R}|h(t)|\leq(\max\nu+1)(2R)^m$, so $h$ has order
at most $m$, and $\rho=m$ is an integer.  The limit $\nu$ is
continuous, and the sub-mean value property of $\log|h|$ over discs
$\bD(t,\varepsilon|t|)$, which meet $\bE$ in area $o(|t|^2)$, shows
that it is the indicator of $h$.  So $h$ has completely regular
growth.
\end{proof}

\begin{lemma}[Power substitution]
\label{prop:power}
Let $h$ be an entire function of finite positive order, $m$ a positive
integer, and $h_m(s)=h(s^m)$.  Then $h$ has completely regular growth
if and only if $h_m$ does, and $\iota_{h_m}(\varphi)=\iota_h(m\varphi)$.
\end{lemma}

\begin{proof}
The order of $h_m$ is $m$ times that of $h$, and
$\iota_{h_m}(\varphi)=\iota_h(m\varphi)$ by the definition of the
indicator.  For large $|s_j|$, $s\mapsto s^m$ maps a disc
$\bD(s_j,r_j)$ with $r_j\leq|s_j|$ into a disc of radius
$m(2|s_j|)^{m-1}r_j$ about $s_j^m$, and the sum of these radii over
$|s_j|<R$ is $O(R^{m-1})\,o(R)=o(R^m)$.  Off the images of the
exceptional discs of $h_m$, every $m$th root of $t$ avoids those
discs, so the asymptotics of $\log|h_m|$ give those of $\log|h|$.
Conversely, let $\bD(t_j,r_j)$ be exceptional discs for $h$, so that
$F(u)=\sum_{|t_j|<u}r_j=o(u)$ and $r_j=o(|t_j|)$.  For large $|t_j|$,
the preimage of $\bD(t_j,r_j)$ lies in discs of radius
$2r_j|t_j|^{1/m-1}$ about the $m$th roots of $t_j$, and partial
summation gives
\begin{equation*}
 \sum_{|t_j|<R^m}r_j|t_j|^{1/m-1}
 =F(R^m)R^{1-m}+\Bigl(1-\frac1m\Bigr)\int_1^{R^m}F(u)u^{1/m-2}\,du+O(1)
 =o(R).
\end{equation*}
Off these discs, the asymptotics of $\log|h|$ give those of
$\log|h_m|$.
\end{proof}

\subsection{Exponential quotients}
\label{sec:notterm}

Completely regular growth is a property of functions of finite order,
studied along rays with exceptional sets as in Levin \cite{Levin}.
Exponential quotients are built through functions of infinite order,
such as $\exp(\exp t)$, which cancel in the end.  Such cancellations
are excluded by Borel's theorem as in Nevanlinna theory, following
Henson and Rubel \cite{HensonRubel}.

As noted after Theorem~\ref{thm:notterm}, each $E_{1,\beta}$ is an
exponential quotient: by the identity of
Section~\ref{sec:definability} with $\alpha=1$,
\[
 E_{1,\beta}(t)=\Bigl(e^t-\sum_{j<\beta-1}\frac{t^j}{j!}\Bigr)
 \Big/t^{\beta-1},
\]
so composing an exponential quotient with $E_{1,\beta}$ gives an
exponential quotient, and every unary $\Lsinc$-term defines one.  Henson
and Rubel \cite{HensonRubel} studied the sums
$\sum_ka_ke^{b_k}$ with polynomials $a_k$ and entire functions $b_k$;
we call these polexpents.  They form a ring $\bP$, as
$e^be^{b'}=e^{b+b'}$.  For $\rho\geq0$, let $\bP_\rho\subseteq\bP$ be
the subring of exponential polynomials whose exponents $b_k$ are
polynomials of degree at most $\rho$, and let $\bM_\rho$ be the field
of meromorphic functions of order at most $\rho$, where the order of
a meromorphic function $h$ is $\limsup_{r\to\infty}\log T(r,h)/\log r$.
Exponential polynomials have completely regular growth
\cite[Lemma~1.3]{HITW15}; see also \cite[Example~4.1]{HITW}.

\begin{lemma}[Borel's theorem]
\label{lem:borel}
Let $b_1,\ldots,b_n$ be entire functions such that no difference
$b_j-b_k$ with $j\neq k$ is a polynomial of degree at most $\rho$.
Then the $e^{b_j}$ are linearly independent over $\bM_\rho$.
\end{lemma}

\begin{proof}
Brownawell \cite[Theorem~1]{Brownawell}, extending Borel
\cite{Borel}, proves this over the ring of entire functions of order
at most $\rho$, and notes before his Theorem~2 that it holds over the
field of meromorphic functions of order at most $\rho$.
\end{proof}

\begin{corollary}[Polexpents of finite order]
\label{cor:polexpent}
For $\rho\geq0$, $\operatorname{Frac}(\bP)\cap\bM_\rho
=\operatorname{Frac}(\bP_\rho)$: a quotient of polexpents has order at
most $\rho$ if and only if it is a quotient of exponential polynomials
whose exponents have degree at most $\rho$.  In particular, a
polexpent of order at most $\rho$ lies in $\bP_\rho$.
\end{corollary}

\begin{proof}
An exponential polynomial in $\bP_\rho$ is entire of order at most
$\rho$, and $\bM_\rho$ is a field, so
$\operatorname{Frac}(\bP_\rho)\subseteq\bM_\rho$.  Conversely, let
$h=\Phi/\Psi\in\bM_\rho$ with $\Phi,\Psi\in\bP$ and $\Psi\not\equiv0$.
Write $\Phi=\sum_ka_ke^{b_k}$ and $\Psi=\sum_kc_ke^{b_k}$ over a
common finite family of exponents $b_k$, and call $b_j$ and $b_k$
equivalent if $b_j-b_k$ is a polynomial of degree at most $\rho$.  For
representatives $b_\ell$ of the classes, with $0$ representing its
class if it occurs,
\begin{equation*}
 \Phi=\sum_\ell\Phi_\ell e^{b_\ell},\quad
 \Psi=\sum_\ell\Psi_\ell e^{b_\ell},\qquad
 \Phi_\ell=\sum_{b_k\sim b_\ell}a_ke^{b_k-b_\ell},\quad
 \Psi_\ell=\sum_{b_k\sim b_\ell}c_ke^{b_k-b_\ell},
\end{equation*}
with $\Phi_\ell,\Psi_\ell\in\bP_\rho$.  Then
$\sum_\ell(\Phi_\ell-h\Psi_\ell)e^{b_\ell}=0$ with coefficients in
$\bM_\rho$, so $\Phi_\ell=h\Psi_\ell$ for every $\ell$ by
Lemma~\ref{lem:borel}.  As $\Psi\not\equiv0$, some
$\Psi_\ell\not\equiv0$, and $h=\Phi_\ell/\Psi_\ell$.  If $\Psi=1$,
then $\Psi_\ell$ is $1$ for the class of $0$ and $0$ for the others,
so $h=\Phi_\ell\in\bP_\rho$ for that class.
\end{proof}

\begin{corollary}[Exponential quotients]
\label{lem:terms}
Every exponential quotient is a quotient of polexpents.  So an
exponential quotient of finite order $\rho$ is $\Phi/\Psi$ for
exponential polynomials $\Phi$ and $\Psi\not\equiv0$ whose exponents
have degree at most $\rho$.
\end{corollary}

\begin{proof}
The ring $\bP$ contains $e^b$ for every entire $b$.  By induction,
every exponential quotient is $\Phi/\Psi$ with $\Phi,\Psi\in\bP$ and
$\Psi\not\equiv0$: this is clear for sums and products,
$e^{\Phi/\Psi}\in\bP$ because $\Phi/\Psi$ is entire, and a quotient of
two such quotients is again one.
Corollary~\ref{cor:polexpent} gives the rest.
\end{proof}

\begin{proposition}[Regular growth of terms]
\label{prop:terms-crg}
Every exponential quotient of finite positive order, in particular
every entire function of finite positive order given by a unary
$\Lsinc$-term, has completely regular growth and integer order.
\end{proposition}

\begin{proof}
If the order is $\rho$, Corollary~\ref{lem:terms} gives an element of
$\operatorname{Frac}(\bP_\rho)$, and Lemma~\ref{lem:quot-crg} gives
the conclusion.  Terms define exponential quotients by the formula
for $E_{1,\beta}$ above.
\end{proof}

Proposition~\ref{prop:terms-crg} extends to $\Lsinc$ a familiar
property of $\Lexp$: unary $\Lexp$-terms of finite order are
exponential polynomials, by Corollary~\ref{cor:polexpent}, which have
completely regular growth and integer order \cite{HITW15}; unary
$\Lsinc$-terms of finite order, though only quotients of exponential
polynomials, still do.

Finite order alone does not give completely regular growth, which
forces $\log M_h(r)/r^\rho$ to converge.  The gap series
$F(t)=\sum_{k\geq0}(t/4^k)^{4^k}$ has order $1$ and positive
coefficients, and its $k$th term at $t=r$ is $\exp(rue^{-u})$ with
$u=\log(r/4^k)$; so $\log M_F(r)/r=\max_kue^{-u}+o(1)$ varies
periodically in $\log_4r$, between about $0.31$ and $1/e$.  Closer to
$t\mapsto f(t,0)$ is the Poincar\'e function $L$ of $s^4+4s$, of order
$1$; by the result of Derfel, Grabner, and Vogl recalled in
Section~\ref{sec:growth}, it lacks completely regular growth too, as
$s^4+4s$ has three distinct critical values, so is conjugate neither
to $s^4$ nor to a Chebyshev polynomial.

\begin{question}
\label{q:defcrg}
Does every exponentially definable entire function of finite positive
order have completely regular growth?  If so, $f$ is not exponentially
definable, by Theorem~\ref{thm:crg}.
\end{question}

\begin{proof}[\normalfont\bfseries Proof of Theorem~\ref{thm:notterm}]
The first claim is Theorem~\ref{thm:crg}.  If $f_0$ were an
exponential quotient, then as it has order $1$
(Proposition~\ref{prop:order-main}), Proposition~\ref{prop:terms-crg}
would give it completely regular growth, contradicting
Theorem~\ref{thm:crg}.  If $f$ were given by an $\Lsinc$-term in $x$
and $y$, substituting $0$ for $y$ would give a term in $t$ for $f_0$, and by
the formula for $E_{1,\beta}$ above, $f_0$ would be an exponential
quotient.
\end{proof}

\subsection{Growth for the maps \texorpdfstring{$P_{c,d}$}{P(c,d)}}
\label{sec:Cd}

Our main goal in this section is the following theorem, proved after
Lemma~\ref{lem:rotating}.

\begin{gthm}[Growth and exponential quotients for $P_{c,d}$]
\label{thm:notterm-d}
For the maps $P_{c,d}$ of \eqref{eq:P-d}, with $d\geq2$ and $0<|c|<1$,
and the objects built from them as in Section~\ref{sec:Pcd}, let
$\rho>0$ be given by $|c|^\rho=1/d^2$.  If $\arg c/2\pi$ is
irrational, or if $\rho<(d^2-1)/2$, then $t\mapsto f_{c,d}(t,0)$ does
not have completely regular growth and is not an exponential
quotient.  So $f_{c,d}$ is not given by any $\Lsinc$-term in $x$ and
$y$.
\end{gthm}

For $d=2$ the condition $\rho<3/2$ includes $c=\frac14$, recovering
Theorem~\ref{thm:crg}, and $c=-\frac14$, of order $1$.  By \eqref{eq:symmetry-d}, $h(t)=f_{c,d}(t,0)$ is
$tF_d(t^{d^2-1})$ with $F_d$ entire of order $\rho/(d^2-1)$, so the
condition $\rho<(d^2-1)/2$ says that $F_d$ has order less than $1/2$.  Combining the invariance under rotation by $\arg c$ with the
symmetry, the same argument shows that if $\arg c/2\pi=j/k$ in lowest
terms, it suffices that $\rho<\operatorname{lcm}(k,d^2-1)/2$, which for
$d=2$ includes $c=-\frac12$, of order $2$.

Throughout this section, $d$, $c$ and $\rho$ are as in
Theorem~\ref{thm:notterm-d}, but the hypothesis on $\arg c$ is used
only where stated.  The Green function and its pullback
\begin{align*}
 \Gm_{c,d}(p)&=\lim_{n\to\infty}d^{-2n}\log^+|Q_{c,d}^{-n}(p)|,\\
 \Gm_{c,d}(H_{c,d}(t,0))=A_{c,d}(t)
 &=\lim_{n\to\infty}d^{-2n}\log^+|H_{c,d}(c^{-n}t,0)|
\end{align*}
satisfy $\Gm_{c,d}(Q_{c,d}^{-1}p)=d^2\Gm_{c,d}(p)$ and
$A_{c,d}(t/c)=d^2A_{c,d}(t)$, and \eqref{eq:f-functional-cd-d} gives,
in place of \eqref{eq:g-identity},
\begin{equation}
 \bigl(2g_{c,d}(t,0)\bigr)^d=f_{c,d}(t,0)-c\,f_{c,d}(t/c,0).
 \tag{\ref*{eq:g-identity}$^d$}\label{eq:g-identity-d}
\end{equation}

\begin{proposition}[Order]
\label{prop:order-cd}
The function $h(t)=f_{c,d}(t,0)$ has order exactly $\rho$ and finite
positive type, and $A_{c,d}$ is not identically $0$.
\end{proposition}

\begin{proof}
As $P_{c,d}^{-1}(x,y)=\bigl(2y,(x-(2y)^d)/(2c)\bigr)$ has degree $d$,
$Q_{c,d}^{-1}$ has degree $d^2$, and the proof of
Proposition~\ref{prop:order-main} applies with $t/c$, $d^2$ and
\eqref{eq:g-identity-d} in place of $4t$, $4$ and \eqref{eq:g-identity},
as $|c^{-n}t|^\rho=d^{2n}|t|^\rho$.
\end{proof}

For complex $c$ the points $c^{-n}t$ turn from ray to ray, and two
estimates replace the comparison of terms in the proof of
Theorem~\ref{thm:crg}.  With $h$ as in
Proposition~\ref{prop:order-cd}, first, there is a
constant $\kappa$ depending only on $c$ and $d$ with
\begin{equation*}
 \Bigl|\log^+\bigl\|H_{c,d}(t,0)\bigr\|
 -\max\Bigl(\log^+|h(t)|,\ \frac1d\log^+|h(t/c)|\Bigr)\Bigr|\leq\kappa,
\end{equation*}
in the maximum norm: by \eqref{eq:g-identity-d}, if $u=h(t)$,
$v=g_{c,d}(t,0)$ and $w=h(t/c)$, then $(2v)^d=u-cw$, so
$\max(1,|u|,|v|)$ and $\max(1,|u|,|w|^{1/d})$ are within constant
factors of each other.  Second, the discs covering a set $\bE$ as in
the definition of completely regular growth meet every radial segment
$\{se^{i\psi}:0\leq s\leq R\}$ in a set of length $o(R)$, uniformly in
$\psi$, since the discs meeting it have centres of modulus $O(R)$.

\begin{lemma}[Rotating rays]
\label{lem:rotating}
Let $\iota$ be the indicator of $h$.  Then for all $t\neq0$,
\begin{equation*}
 0\leq A_{c,d}(t)\leq d\,|t|^\rho\sup_{k\in\Z}\iota(\arg c^kt)^+,
\end{equation*}
with equality if $h$ has completely regular growth.
\end{lemma}

\begin{proof}
Fix $t_0$ with $|t_0|=1$, and for $s>0$ put $t_n(s)=c^{-n}st_0$, so
that $t_n(s)/c=t_{n+1}(s)$ and $|t_n(s)|^\rho=d^{2n}s^\rho$; write
$\iota_n=\iota(\arg c^{-n}t_0)^+$, the value of $\iota^+$ at the angle
of $t_n(s)$, and $\mu=\sup_k\iota(\arg c^kt_0)^+$.  For every
$\varepsilon>0$, $\log^+|h(re^{i\varphi})|\leq(\iota(\varphi)^++\varepsilon)r^\rho$
for all large $r$, uniformly in $\varphi$ \cite[Ch.~I]{Levin}.  With
the first estimate, this gives
\begin{equation*}
 d^{-2n}\log^+\bigl\|H_{c,d}(t_n(s),0)\bigr\|
 \leq s^\rho\max\bigl(\iota_n,\ d\,\iota_{n+1}\bigr)+d\varepsilon s^\rho+o(1)
 \leq d(\mu+\varepsilon)s^\rho+o(1),
\end{equation*}
and letting $n\to\infty$ and then $\varepsilon\to0$ gives the
inequality.

Now suppose that $h$ has completely regular growth, and fix
$0<s_0<s_1$.  By the second estimate, the set of $s\in[s_0,s_1]$ with
$t_n(s)$ or $t_{n+1}(s)$ in $\bE$ has measure $o(1)$.  Outside it, as
completely regular growth is uniform in the angle,
$d^{-2n}\log^+|h(t_n(s))|=s^\rho\iota_n+o(1)$ and
$d^{-2n}\log^+|h(t_{n+1}(s))|=d^2s^\rho\iota_{n+1}+o(1)$, and so, by
the first estimate,
\begin{equation*}
 d^{-2n}\log^+\bigl\|H_{c,d}(t_n(s),0)\bigr\|
 =s^\rho\max\bigl(\iota_n,\ d\,\iota_{n+1}\bigr)+o(1).
\end{equation*}
The angles of $c^{-n}t_0$, $n\geq0$, have the same closure as those of
$c^kt_0$, $k\in\Z$ (by periodicity if $\arg c/2\pi$ is rational, by
density otherwise), so there are $n_j\to\infty$ with
$\iota_{n_j+1}\to\mu$; as $\iota_{n_j}\leq\mu$ and $d>1$, the maximum
tends to $d\mu$.  So along $n_j$ the left-hand side converges in
measure on $[s_0,s_1]$ to $d\mu s^\rho$, and pointwise to
$A_{c,d}(st_0)$.  Hence $A_{c,d}(st_0)=d\mu s^\rho$ almost everywhere
on $[s_0,s_1]$, and everywhere by continuity.
\end{proof}

For $c=\frac14$ and $d=2$, every $c^kt$ lies on the ray of $t$, and
Lemma~\ref{lem:rotating} is Lemma~\ref{lem:crg} with its equality case.

\begin{proof}[\normalfont\bfseries Proof of Theorem~\ref{thm:notterm-d}]
Suppose that $h$ has completely regular growth.  By
Lemma~\ref{lem:rotating}, $A_{c,d}(re^{i\varphi})=r^\rho\nu(\varphi)$,
with $\nu$ continuous, not identically $0$ by
Proposition~\ref{prop:order-cd}, and invariant under rotation by $\arg c$; as
$\sigma_d$ preserves the maximum norm, \eqref{eq:symmetry-d} makes
$\nu$ invariant under rotation by $2\pi/(d^2-1)$ as well.  As in the
proof of Theorem~\ref{thm:crg}, harmonicity on $\{A_{c,d}>0\}$ gives
$\nu''+\rho^2\nu=0$ on each component of $\{\nu>0\}$.  A positive
$2\pi$-periodic solution would need $\rho\in\Z$, and then it changes
sign; so each component is an arc at whose ends $\nu$ vanishes, of
length exactly $\pi/\rho$.  If $\arg c/2\pi$ is irrational, $\nu$ is
constant, so it has no such arcs, a contradiction.  If
$\rho<(d^2-1)/2$, then $\pi/\rho>2\pi/(d^2-1)$, so such an arc and its
rotation by $2\pi/(d^2-1)$ overlap without coinciding, though both are
components of $\{\nu>0\}$, again a contradiction.  Finally, if $h$ were an
exponential quotient, Proposition~\ref{prop:terms-crg} would give it
completely regular growth.  The statement about terms follows as in the proof of
Theorem~\ref{thm:notterm}.
\end{proof}

The sharper condition after Theorem~\ref{thm:notterm-d} leaves open
the cases $\arg c/2\pi=j/k$ with $\rho\geq\ell/2$, $\ell=\operatorname{lcm}(k,d^2-1)$, the first being
$c=\frac12$, $d=2$, with $\rho=2$
and $\ell=3$.  There, arcs of length $\pi/\rho$ can be arranged with the
symmetry; unless $2\rho$ is a multiple of $\ell$ they leave gaps, where
$A_{c,d}$ vanishes on an open sector, so it would suffice to show that
$t\mapsto H_{c,d}(t,0)$ maps no open sector into $\bK^-_{c,d}$.

\begin{proposition}[Non-integer order]
\label{prop:nonint-cd}
Let $d\geq2$ and $0<|c|<1$.  If $\rho$ is not an integer, then
$t\mapsto f_{c,d}(t,0)$ is not an exponential quotient.
\end{proposition}

\begin{proof}
By Proposition~\ref{prop:order-cd},
$t\mapsto f_{c,d}(t,0)$ has order $\rho$.  If it were an exponential
quotient, Proposition~\ref{prop:terms-crg} would make $\rho$ an
integer.
\end{proof}

Proposition~\ref{prop:nonint-cd} uses only the order, and applies to
every entire function of non-integer finite order.  For $d=2$, the
choices $c=\frac13$ and $c=\frac15$ give orders $\log4/\log3$ and
$\log4/\log5$, so this proposition alone excludes exponential
quotients.  The choice $c=\frac14$, convenient for the construction
and the pictures, gives order $1$, where that argument does not apply.
Theorem~\ref{thm:notterm-d} gives the stronger failure of completely
regular growth, including for these three choices of $c$; a
non-integer order does not by itself exclude completely regular
growth.  Together, Theorem~\ref{thm:notterm-d} and
Proposition~\ref{prop:nonint-cd} leave only parameters with $\rho$ an
integer and $\arg c/2\pi$ rational.  For fixed $d$, an integer $\rho$
fixes $|c|=d^{-2/\rho}$, so only countably many $c$ remain.

\subsection{Mittag-Leffler functions}
\label{sec:ML}

Theorem~\ref{thm:notterm} does not show that $f$ is not exponentially
definable, since definitions may use quantifiers, as in
Conjecture~\ref{q:exp}.  Nor does it cover the functions
$E_{\alpha,\beta}$ with $\alpha\geq2$, such as $E_{2,1}(t)=\cosh\sqrt
t$ and $E_{2,2}(t)=\sinh\sqrt t/\sqrt t$, which bring in radicals.

\begin{conjecture}
\label{conj:ML}
If an entire function $h$ given by a unary $\LML$-term has finite
order, then $h=\Phi/\Psi$, where
$\Phi$ and $\Psi\not\equiv0$ are polynomials in $t$ and in functions
$e^{a(t)}$ and $E_{\alpha,\beta}(a(t))$ with polynomials $a$.
\end{conjecture}

\emph{Cancellation.}  By a theorem of P\'olya \cite{Polya},
$E_{\alpha,\beta}(a)$ and $e^a$ have infinite order for every
transcendental entire $a$, as $E_{\alpha,\beta}$ and $\exp$ have
positive order.  So Conjecture~\ref{conj:ML} says that in a term of
finite order the nested occurrences of these functions cancel, as
Corollary~\ref{lem:terms} shows for $\alpha=1$.

\emph{Growth.}  The conjecture would extend Theorem~\ref{thm:notterm}
to these terms.  If $m$ is a multiple of every $\alpha$ involved, then
for large $|s|$ each $E_{\alpha,\beta}(a(s^m))$, by the identity of
Section~\ref{sec:definability}, is a finite sum
$\sum_ka_k(s)e^{b_k(s)}$ with polynomials $b_k$ and functions $a_k$
meromorphic at $\infty$, and so are $\Phi(s^m)$ and $\Psi(s^m)$.  The
argument for exponential polynomials should give such sums completely
regular growth, which passes to $\Phi/\Psi$ as in
Lemma~\ref{lem:quot-crg}, and from $s$ to $t=s^m$ by
Lemma~\ref{prop:power}.

\begin{corollary}[Monomial arguments]
\label{cor:monomial}
The function $f$ is not given by any $\LML$-term in $x$ and $y$ in
which each $E_{\alpha,\beta}$ with $\alpha>1$ is applied to a monomial
$ax^jy^k$, with $a\in\C$.
\end{corollary}

\begin{proof}
Choose $m$ divisible by every $\alpha$ involved, put $y=0$ and
$x=s^m$.  By the identity of Section~\ref{sec:definability},
$E_{\alpha,\beta}(t^\alpha)$ is an entire exponential quotient in $t$,
so each $E_{\alpha,\beta}(as^{mj})$, with $t=a^{1/\alpha}s^{mj/\alpha}$,
is one in $s$.  So $f_0(s^m)$ would be an exponential quotient of
finite order, with completely regular growth by
Proposition~\ref{prop:terms-crg}; by
Lemma~\ref{prop:power}, so would $f_0$, contradicting
Theorem~\ref{thm:crg}.
\end{proof}

\begin{remark}
The same substitution extends Proposition~\ref{prop:terms-crg}.  If
$h$ is entire of finite positive order and given by a unary
$\LML$-term in which each $E_{\alpha,\beta}$ with $\alpha>1$ is
applied to a monomial $at^j$, then $s\mapsto h(s^m)$ is an exponential
quotient, so it has completely regular growth and integer order, and
Lemma~\ref{prop:power} passes this to $h$, whose order is therefore
rational.
\end{remark}

\emph{The difficulty.}  The identity writes $E_{\alpha,\beta}(a)$
through the power $a^{-(\beta-1)/\alpha}$ and the exponentials
$\exp(\omega_\alpha^ka^{1/\alpha})$, which live on a finite covering
of $\C$ branched over the zeros of $a$, infinitely many when $a$ is
transcendental.  The covering cannot be avoided, since the
single-valued functions satisfy relations such as
$E_{2,1}(a)^2-aE_{2,2}(a)^2=1$.  On such a covering the second main
theorem holds with a ramification term, which should be negligible
here, so Borel's theorem should hold.  But the radicals cannot be
cleared as denominators, and exponents can nearly cancel, as
$\sqrt{a+1}-\sqrt a\to0$, so Borel's theorem would have to be applied
one growth scale at a time, with a comparability lemma in the spirit
of Hardy fields.

\emph{Test cases.}  The first terms not covered by
Corollary~\ref{cor:monomial} have nonmonomial polynomial arguments.  Along the
axes, $f(t,0)$ and $g(t,0)$ contain only the powers $t^{3n+1}$ and
$t^{3n+2}$, beginning with $t$ and $-\frac83t^2$, and so do the test
functions
\begin{equation*}
 f_E(t)=\frac{t\,E_{3,2}(1-8t^3)}{E_{3,2}(1)},\qquad
 g_E(t)=-\frac{8t^2E_{3,3}(1-8t^3)}{3E_{3,3}(1)},
\end{equation*}
which are real on $\R$, satisfy $f_E(\omega t)=\omega f_E(t)$ and
$g_E(\omega t)=\omega^2g_E(t)$, and, as $(1-8t^3)^{1/3}=-2t+O(t^{-2})$,
have order $1$ and indicator $2\max_k\cos(\varphi-\pi-2\pi k/3)$,
largest on the negative axis, as $A$ is.  Both have completely regular
growth: $s\mapsto E_{3,2}(1-8s)$ and $s\mapsto E_{3,3}(1-8s)$ do, as
$E_{3,2}$ and $E_{3,3}$ do \cite{Levin}, so by
Lemma~\ref{prop:power} so do their compositions with $s=t^3$, and the
factors $t$ and $t^2$ do not affect completely regular growth.  So $f_E$ is not $f(t,0)$, and $g_E$ only
shares the symmetry of $g(t,0)$.  Terms of
finite order built from such functions, such as $f_E+g_E$ or
$e^tf_E+g_E$, are covered by no result here; controlling them when
nested occurrences cancel to leave finite order is the content of
Conjecture~\ref{conj:ML}.

\section{Prospects for settling Zilber's quasiminimality conjecture}
\label{sec:prospects}

This work began as an attempt to understand the Fatou--Bieberbach
counterexamples to quasiminimality noted by Zilber \cite{ZilberFB}.
It has in turn raised conjectures, stated in
Sections~\ref{sec:topology}, \ref{sec:definability}
and~\ref{sec:ML}: on the shape of $\bS$
(Conjecture~\ref{conj:connected}), on quasiminimality for images of
curves (Conjecture~\ref{q:exp}), and on terms with Mittag-Leffler
functions (Conjecture~\ref{conj:ML}).

The construction and the pictures suggest two complementary
approaches: finding an exponentially definable analogue of the bounded
set $\bS$, or identifying a property of exponential functions that
prevents such an analogue.  The function $f$ itself seems an unlikely candidate for exponential
definability.  Theorem~\ref{thm:notterm} shows that it is not an
exponential quotient, and we expect that it is not exponentially
definable.

But an approximation need not preserve the functional equations of
$f$.  The definition of the reals uses only a definable bounded set
with nonempty interior, and the bounds on $\bS$ follow from two
elementary estimates on a quadratic recurrence
(Lemmas~\ref{lem:horizontal-attraction} and~\ref{lem:escape-region}),
without using the finer structure visible in the pictures.
Question~\ref{q:V} and Conjecture~\ref{q:exp} isolate this
possibility.

Theorem~\ref{thm:notterm} points in the opposite direction.  It shows
that $f$ has a growth irregularity absent from exponential quotients.
Conjecture~\ref{conj:ML} proposes extending the corresponding rigidity
result to terms involving the Mittag-Leffler functions, which
Corollary~\ref{cor:monomial} does when they are applied to monomials.
Even that
would leave a substantial gap: Conjecture~\ref{q:exp} concerns images
of zero curves of terms, not merely the terms themselves.  A natural
further problem is to understand the growth of one exponential term
along branches of the zero curve of another, and to determine whether
such growth restricts the possible images.

The growth obstruction arose from the geometry.  The log-periodic
patterns in the curves of $\bS$ along which $u$ is real, and the
successive levels of zeros of $u$, pictured in \cite{FrankII},
suggested irregular growth along the real axis.  A certified computation confirmed the oscillation, and the
symmetry argument of Theorem~\ref{thm:crg} turned it into a proof.
Thus the pictures lead to a question about exponential definability in
both directions: can one reproduce the bounded image of a curve
without reproducing the dynamics of $f$, or can the regularity of
exponential functions rule it out?

\subsection*{Acknowledgement}
This paper and the underlying code were written and developed with
Claude and ChatGPT.

\bigskip
\noindent Matthew Frank\\
\texttt{mfrank@uchicago.edu}

\end{document}